\documentclass[11pt]{article}
\usepackage{amsmath}
\usepackage{amssymb}
\usepackage{amsthm}
\usepackage{mathrsfs}
\usepackage{xcolor}
\usepackage[all]{xy}
\usepackage{indentfirst}
\usepackage[unicode=true,colorlinks=true,linkcolor=blue,citecolor=blue,urlcolor=blue]{hyperref}
\allowdisplaybreaks
\newtheorem{theorem}{Theorem}[section]
\newtheorem*{theorem*}{Theorem}
\newtheorem{corollary}[theorem]{Corollary}
\newtheorem{remark}[theorem]{Remark}
\newtheorem{lemma}[theorem]{Lemma}
\newtheorem{definition}[theorem]{Definition}

\newtheorem{proposition}[theorem]{Proposition}
\newtheorem{example}[theorem]{Example}
\newtheorem*{proposition*}{Proposition}

\newcommand{\R}{\mathbb{R}}

\newcommand{\be}{\begin{eqnarray*}}
\newcommand{\ee}{\end{eqnarray*}}
\newcommand{\ba}{\begin{align*}}
\newcommand{\bpm}{\begin{pmatrix}}
\newcommand{\epm}{\end{pmatrix}}

\newcommand{\bx}{x}

\newcommand{\N}{\mathbb{N}}
\newcommand{\CK}{\operatorname{CK}}
\newcommand{\GCK}{\operatorname{GCK}}
\newcommand{\FF}{\mathfrak{F}_{p,q}}
\begin{document}
\title{ Fueter--Sce mappings  and topological isomorphisms for partial-slice monogenic functions}
\author{Qinghai Huo$^1$\thanks{This work was partially supported by Fundamental Research Funds for the Central Universities (No. JZ2025HGTB0171) and China Scholarship Council (No. 202506690055).}
,\ Irene Sabadini$^2$\thanks{This work was partially supported by PRIN 2022 {\em Real and Complex Manifolds: Geometry and Holomorphic Dynamics. I.S. is a member of GNSAGA of INdAM}.}\ ,
 and Zhenghua Xu$^1$\thanks{This work was partially supported by  Fundamental Research Funds for the Central Universities (No. JZ2025HGTG0250) and China Scholarship Council (No. 202506690052).}\\
 \\
\emph{$^1$\small School of Mathematics, Hefei University of Technology,}
\emph{\small  Hefei, 230601, P.R. China}\\
\emph{\small E-mail address:  2022800145@hfut.edu.cn;  zhxu@hfut.edu.cn}
\\
\emph{\small $^2$Dipartimento di Matematica, Politecnico di Milano,}
\emph{\small Via E. Bonardi, 9, 20133 Milano, Italy} \\
\emph{\small E-mail address:   irene.sabadini@polimi.it}
}

\maketitle

\begin{abstract}
The celebrated Fueter theorem, proved in 1934, constructs axial regular functions of one quaternionic variable from holomorphic functions. This theorem was extended by Sce in   1957  to the case of Clifford algebra valued functions in $\mathbb{R}^{n+1}$ for odd $n$.  This two-step construction yields the Fueter--Sce mapping that can be interpreted,  in modern terms, as a bridge between the theories of   slice monogenic and monogenic functions.
The recent  concept of partial-slice monogenic functions encompasses both slice monogenic and monogenic functions as special cases. In this paper, we focus on Fueter--Sce mappings and topological isomorphisms within this new framework.
We introduce the  so-called twisted Fueter mapping, which induces a topological isomorphism of right Clifford modules between the spaces of partial-slice monogenic functions and monogenic functions with  a partial-slice structure on any ball, both equipped with the compact-open $C^\infty$  topology. In particular,  this mapping  establishes a topological isomorphism between slice monogenic and axially monogenic functions on balls in arbitrary dimensions. Unlike the classical Fueter--Sce mapping, which is generally non-injective, our twisted counterpart is invertible with a continuous inverse. We further extend this isomorphism to the corresponding function spaces on spherical shells, including exterior domains as a special case. As a byproduct, we construct a continuous right inverse for the Fueter--Sce mapping in this setting when $q$ is odd. Our results rely on new Taylor expansions for both function classes, the construction of Kelvin polynomial bases, and three fundamental estimates.
\end{abstract}
{\bf Keywords:}\quad Clifford analysis; monogenic function; slice monogenic function;
topological isomorphism; Fueter theorem\\
{\bf MSC (2020):}\quad  Primary: 30G35;  Secondary:  31B05, 46E10
\section{Introduction}
As a generalization of holomorphic functions of one complex variable, hypercomplex analysis focuses  on the functions over general algebras which
are null solutions of Dirac-type operators.  The theory  dates back to the work of  Fueter \cite{Fueter} and Moisil  \cite{Moisil}, who in the 1930s   studied    regular functions of a quaternionic variable. It was subsequently extended to monogenic functions over Clifford algebras. The literature on monogenic functions is extensive, see e.g.  \cite{Brackx,DSS,Gilbert,Gurlebeck} and for more historical details one may consult \cite{bookSce}.

In 2006, Gentili and Struppa \cite{Gentili-Struppa-06,Gentili-Struppa-07} introduced a new theory of regular functions of a quaternionic variable, called slice-regularity, which contains polynomials of a quaternionic variable and  the convergent  series of the form $\sum\limits q^na_n$, where $q, a_n$ belong to the noncommutative algebra  of quaternions. Except for constant functions, these series are not regular in the sense of Fueter.  In 2009, Colombo, Sabadini and Struppa \cite{Colombo-Sabadini-Struppa-09} generalized  this idea to higher dimensions and introduced  slice monogenic functions   in Clifford algebras. The slice regularity can also be studied in the  non-commutative and non-associative algebra of octonions \cite{Gentili-Struppa-10} and general real alternative  algebras   \cite{Ghiloni-Perotti-11}. For more results of slice regular and slice monogenic functions, see  \cite{Colombo-Sabadini-Struppa-11,CSS2,GalSab,Gentili-Stoppato-Struppa-13} and the references therein.

 The two theories   of monogenic and  slice monogenic functions can be related, for example, using the Fueter construction \cite{Fueter}. In fact, Fueter  provided a method to   construct  regular  functions of one quaternionic variable from  holomorphic  functions of one complex variable.  The method was generalized by Sce \cite{Sce} to higher dimensions  $\mathbb{R}^{n+1}$  for odd $n\in \mathbb{N}$. More precisely,  the  Fueter--Sce construction is a two-step procedure. The second step, given by the Fueter--Sce mapping $(-\Delta)^{\frac{n-1}{2}}$, takes slice monogenic functions  induced by holomorphic  functions defined on  intrinsic domains into  axially monogenic  functions \cite{Colombo-Sabadini-Sommen-10},  where $\Delta$ denotes  the Laplacian in $\mathbb{R}^{n+1}$ and $n$ is odd.  We note that in the literature,  $\Delta^{\frac{n-1}{2}}$ is also used.  To deal with the even case, Qian \cite{Qian-97}  in 1997 used the fractional Laplacian in terms of Fourier  multipliers, see also \cite{Qian-01}.
In particular, Qian originally  defined  the fractional Laplacian $\tau$ on the functions $x^{-k}, k\in \mathbb{N}\setminus \{0\}$ and then used Kelvin inversion $I$ to obtain  monogenic monomial functions in $\mathbb{R}^{n+1}$:
 \begin{equation}\label{qian}
P^{(-k)}( x)=\tau [ x^{-k} ], \quad P^{(k-1)}(x)=I[ P^{(-k)}](x),  \quad k\in \mathbb{N}\setminus \{0\},\end{equation}
where  $\tau=(-\Delta)^{\frac{n-1}{2}}$  is defined  by  the Fourier transformation $\mathcal{F}$ in   $\mathbb{R}^{n+1}$ as
$$\tau f(x)=\mathcal{F}^{-1} \big[  (2\pi | \xi|)^{n-1} \mathcal{F}[f](\xi) \big](x).$$
This approach requires suitable assumptions on the functions under consideration to ensure that they define tempered distributions and that multiplication by the corresponding Fourier multiplier is well defined, see e.g. \cite{Colombo-Martino-Pinos-26,Huo-Sabadini-Xu-26-2}. For example, when $n=2$,  the slice monogenic function  $f(x)=x$ on  $\mathbb R^3$ does not belong to the natural domain of the fractional Laplacian defined above in the setting of tempered distributions.

Another relation  between  the two classes of monogenic functions and  slice monogenic functions is given by Radon and dual Radon transforms for Clifford algebras valued functions \cite{Bures-Lavicka-Soucek,Colombo-Sabadini-Soucek-15}.  In \cite[Theorems A and B]{Colombo-Sabadini-Soucek-15}, Colombo et al. established linear isomorphisms via the dual Radon and Radon transforms between entire monogenic functions and corresponding subspaces of entire generalized slice monogenic functions, as well as between the corresponding spaces of functions analytic at infinity. The Radon transform in Clifford analysis on hyperbolic space was also considered in \cite{Eelbode-Sommen}.

In 2023, the notion of    \textit{generalized partial-slice monogenic functions} (\textit{partial-slice monogenic functions} for short)  was introduced to provide a common setting for monogenic and slice monogenic functions  \cite{Xu-Sabadini}.   For more results  in this new setting, see e.g. \cite{Hu-Ding,Huo-24,Huo-Sabadini-Xu-26,Huo-Sabadini-Xu-26-2,Xu-Sabadini-3,Xu-Sabadini-2,Xu-Sabadini-4,Xu-Sabadini-26}.   The concept of partial-sliceness has also been developed over an alternative $\ast$-algebra by Ghiloni and Stoppato \cite{Ghiloni-Stoppato-24-1,Ghiloni-Stoppato-24-2}, where  a unified theory of regularity in one hypercomplex variable was proposed, called $T$-regular functions.  The Fueter--Sce phenomenon for $T$-regular functions over  associative $\ast$-algebras has been studied by \cite{Ghiloni-Stoppato-25}.   For more Fueter-Sce theorems and related results in various settings, see e.g.  \cite{De-Diki-Adan,De-Adan,Eelbode,Eelbode-Sou-Van,Fei,Perotti-26,Qian-15,Sommen-00}.

It is crucial to note that, for odd $n\geq 3$, the  Fueter--Sce mapping is  non-injective but is surjective in the sense of \cite{Colombo-Sabadini-Sommen-11,Colombo-Sabadini-Sommen-13}.
The main purpose of this paper is to construct a topological isomorphism, with a continuous inverse, between the spaces of  partial-slice monogenic functions and of monogenic functions with partial-slice structure. In particular, we construct the so-called twisted Fueter mapping, which induces a topological isomorphism as follows.
\begin{theorem}[see Theorem \ref{thm:same-ball}]\label{thm:introduction-main}
For $0<R\leq+\infty$, let $B_R=\{x\in\R^{n+1}:|x|<R\}$. The twisted Fueter mapping $\FF$ is a topological isomorphism of right $\R_n$-modules
$$\FF:\mathcal{SM}_{(p,q)}(B_R)\xrightarrow{\ \cong\ }\mathcal M_{(p,q)}(B_R),$$
where $\mathcal{SM}_{(p,q)}(B_R)$ denotes the space of   partial-slice monogenic functions of type $(p,q)$ on the ball $B_R$ and $\mathcal M_{(p,q)}(B_R):=\mathcal M(B_R)\cap\mathcal S_{(p,q)}(B_R)$ denotes the space of monogenic functions with partial-slice structure of type $(p,q)$ on the same  ball $B_R$, both equipped with the compact-open $C^\infty$ topology.
\end{theorem}
Theorem \ref{thm:introduction-main} gives a complete characterization of monogenic functions with a prescribed partial-slice structure on a ball in terms of partial-slice monogenic functions of the same type on that ball.
As a special case, the twisted Fueter mapping  gives a topological isomorphism between the spaces of slice monogenic and axially monogenic functions defined on any ball for all dimensions (see Corollary \ref{cor:p0-same-ball}).  For odd $q$, the twisted Fueter mapping can be  realized via the Fueter-Sce mapping and two Kelvin transforms, see (\ref{eq:Kelvin-Fueter-punctured}) and  Proposition \ref{ball-odd}.    Unlike the Fueter--Sce mapping $(-\Delta)^N$, which lowers the degree of homogeneous polynomials by $q-1$ for odd $q=2N+1\geq3$ (Theorem~\ref{surjectivity}), the twisted Fueter mapping preserves homogeneous degrees (Proposition~\ref{main}). Its definition by Kelvin polynomial bases in \eqref{Kelvin-Fueter-mapping-polynomials} applies to every $q\geq1$ without requiring a fractional Laplacian. Moreover, the twisted Fueter mapping has a continuous inverse on any ball (Theorem~\ref{thm:same-ball}), whereas the classical Fueter--Sce mapping has a nontrivial kernel for odd $q\geq3$ (Corollary~\ref{thm:ordinary-fueter-kernel}); see also Remark~\ref{rem:ordinary-vs-kelvin}.  These results differ from the Radon-transform isomorphisms in \cite{Colombo-Sabadini-Soucek-15}: the present construction uses Kelvin polynomial bases and establishes a continuous inverse in the compact-open $C^\infty$ topology for the function spaces defined in any ball in Theorem~\ref{thm:same-ball}.

As a byproduct, we construct a continuous right inverse for the Fueter--Sce mapping in the partial-slice setting (see Theorem~\ref{thm:ordinary-ball-surjective}). While the inverse Fueter mapping theorems in \cite{Colombo-Sabadini-Sommen-11,Colombo-Sabadini-Sommen-13} use integral representations, our construction uses the harmonic Fischer decomposition to select homogeneous preimages and estimate their sum on the same ball.

The proofs of all our results do not require Fourier transforms of distributions. Instead, our approach relies on the construction of Kelvin polynomial bases (see Theorem \ref{bases}) and new Taylor expansions for the two function classes under consideration (see Theorem \ref{thm:homogeneous-taylor}), together with three fundamental estimates. First, we establish a two-radius Bernstein inequality for homogeneous Clifford-valued polynomials in Lemma \ref{lem:bernstein-homogeneous}, which is used to derive estimates for the CK-extension and, through Proposition~\ref{prop:homogeneous-series}, to control series of homogeneous polynomials and their derivatives. Second, we establish growth estimates for the CK-extension and GCK-extension of homogeneous polynomials in Lemma \ref{lem:CK-poly}.
Third, Lemma \ref{lem:spectrum} provides degree-dependent norm estimates for the twisted Fueter mapping on homogeneous partial-slice monogenic polynomials. More precisely, it compares the \(L^2\)-norms of the restrictions to $\mathbb S^p$ of a homogeneous partial-slice monogenic polynomial and of its twisted Fueter image, and establishes an \(L^\infty\)-estimate for the image on $\mathbb S^n$. The explicit multipliers in \eqref{eq:spectrum-fischer-coeff}, derived from the parameter dependence of Fischer components in Lemma~\ref{lem:parameter-fischer}, yield the degree-dependent bounds in Lemma~\ref{lem:spectrum}. These bounds provide the quantitative basis for the continuity of the twisted Fueter mapping and its inverse in Theorem~\ref{thm:same-ball}.

The paper is organized into four sections, besides this Introduction, followed by an appendix.

Section 2 recalls some preliminary notions and results on Clifford algebras and partial-slice monogenic functions, including the Representation Formula and the Taylor series expansion in terms of Fueter polynomials.

In Section 3, we establish Kelvin polynomial bases and new Taylor expansions for partial-slice monogenic functions and monogenic functions with partial-slice structure. To this end, we recall CK-extension for partial-slice monogenic functions, generalized CK-extensions for monogenic functions, and the CK--GCK intertwining formula for the  Fueter--Sce mapping  in Theorem \ref{thm:ampa-fueter-ck-gck}. We then obtain the dimensions of the homogeneous $\mathbb{R}_n$-valued polynomials of degree $k$ in $\mathbb R^{n+1}$ in  the spaces of partial-slice  monogenic functions and of monogenic functions with partial-slice structure, see (\ref{dimensions}),  which allow us to construct polynomial bases in Theorem~\ref{bases} by Kelvin transforms. Thus we can establish the new Taylor series expansions in Theorem \ref{thm:homogeneous-taylor}.

In Section 4, we define the twisted Fueter mapping on polynomials by means of the Kelvin polynomial bases and prove that it is a degree-preserving isomorphism of right Clifford modules in Proposition~\ref{main}. For odd $q$, we obtain its differential realization in terms of the Fueter--Sce mapping and two Kelvin transforms, see \eqref{eq:Kelvin-Fueter-punctured}. We then construct a polynomial right inverse of the Laplacian, which allows us to establish the surjectivity of the Fueter--Sce mapping on homogeneous polynomial spaces and describe all homogeneous polynomial preimages in Theorem~\ref{surjectivity}. We also characterize the kernel of the Fueter--Sce mapping for partial-slice monogenic functions on balls in Corollary~\ref{thm:ordinary-fueter-kernel}.

In Section 5, we extend the twisted Fueter mapping from polynomials to functions and establish topological isomorphisms between the spaces of partial-slice monogenic functions and of monogenic functions with partial-slice structure. To this end, we derive growth estimates for CK-extensions and generalized CK-extensions in Lemma~\ref{lem:CK-poly}, together with degree-dependent norm estimates for the twisted Fueter mapping in Lemma~\ref{lem:spectrum}. These estimates allow us to prove the topological isomorphism on balls for all $q\geq1$ in Theorem~\ref{thm:same-ball}. We also establish an intertwining identity with CK-extension and generalized CK-extension  in Theorem~\ref{thm:kelvin-ck-gck} and construct a continuous right inverse for the Fueter--Sce mapping when $q$ is odd in Theorem~\ref{thm:ordinary-ball-surjective}.
Finally, using Laurent series expansions, we extend the topological isomorphism to the corresponding function spaces on spherical shells in Theorem~\ref{thm:Kelvin-annuli}, with the exterior domain case following as a special case in Corollary~\ref{cor:Kelvin-exterior}.

Appendix~\ref{app:jacobi} collects the Jacobi polynomial identities used in Lemma~\ref{lem:CK-poly}, and Appendix~\ref{app:parameter-fischer} contains the proof of Lemma~\ref{lem:parameter-fischer}.
\section{Preliminaries}
In this section, we collect some preliminary results on Clifford algebras and on   partial-slice monogenic
functions recently introduced  in \cite{Xu-Sabadini}.
\subsection{Clifford algebras}
Denote by $\mathbb{N}$ the set of all  nonnegative  integers. For $n\in  \mathbb{N}\setminus \{0\},$ let $\{e_1,e_2,\ldots, e_n\}$ be the standard orthonormal basis for  $\mathbb{R}^n$. The real Clifford algebra  $\mathbb{R}_{n}$ is generated  by these basis   assuming that
  $$e_i e_j + e_j e_i= -2\delta_{ij}, \quad 1\leq i,j\leq n,$$
where $\delta_{ij}$ is the Kronecker symbol.
Each element in  $\mathbb{R}_{n}$ can be written as
 $$a=\sum_A a_Ae_A, \quad a_A\in \mathbb{R},$$
 where $e_A=e_{j_1}e_{j_2}\cdots e_{j_r},$
$A=\{j_1,j_2, \cdots, j_r\}\subseteq\{1, 2, \cdots, n\}$ with $1\leq j_1< j_2 < \cdots < j_r \leq n,$ and  set $ e_\emptyset=e_0=1$.

As a real  vector space, the dimension of $\mathbb{R}_n$  is $2^{n}$.  For $a=\sum_A a_Ae_A$ and $b=\sum_A b_Ae_A$ in $\R_n$, write $\langle a,b\rangle=\sum_A a_Ab_A$ for the Euclidean inner product. The Euclidean norm of $a$ is $|a|=\sqrt{\langle a,a\rangle}=\left(\sum_A|a_A|^2\right)^{1/2}$. For $k=0,1,\ldots,n$, the real linear subspace $\mathbb{R}_n^k$ of $\mathbb{R}_n$, called $k$-vectors, is  generated by the $\begin{pmatrix} n\\k\end{pmatrix}$ elements of the form
 $$e_A=e_{i_1}e_{i_2}\cdots e_{i_k},\quad 1\leq i_1<i_2<\cdots<i_k\leq n.$$
In particular, the element $a_{0}=a_{\emptyset}$ is called the scalar part of $a$.

The Clifford conjugation of $a$ is  defined as
$$\overline{a} =\sum_Aa_A\overline{e_A},$$
 where $\overline{e_{j_1}\ldots e_{j_r}}=\overline{e_{j_r}}\ldots\overline{e_{j_1}},\ \overline{e_j}=-e_j,1\leq j\leq n,$ and $ \overline{e_0}=e_0=1$.

The set of  paravectors of $\mathbb{R}_n$ is   $\mathbb{R}_n^{0} \oplus \mathbb{R}_n^{1}$, which shall  be identified with $\mathbb{R}^{n+1}$ via
$$(x_0,x_1,\ldots,x_n) \longmapsto    x=\sum_{i=0}^{n}e_ix_i.$$
For a paravector $ x\neq0$, its norm is given by $| x|=( x\overline  x)^{1/2}$  and so its inverse is given by $ x^{-1}=  \overline{ x}| x|^{-2}.$
\begin{proposition}(\cite[Theorem 3.14]{Gurlebeck}) \label{paravectors}
 For all  $a\in\mathbb R_n$  and paravectors $x\in\mathbb R^{n+1}$, it holds that
\[
|xa|=|ax|=|x|\,|a|.\]
\end{proposition}
\subsection{Partial-slice monogenic functions}
Let $n\in  \mathbb{N}\setminus \{0\}$ and   consider functions $f:\Omega\longrightarrow  \mathbb{R}_{n}$, where $\Omega $ is an open set in $\R^{n+1}$. Throughout this paper, let $p\in \{0,1,\ldots,n-1\}, q=n-p$, and    split the paravector  $x$ in the Clifford algebra $\mathbb{R}_{n}$ as
$$x=\boldsymbol{x}_p+\underline{\boldsymbol{x}}_q \in\R^{p+1}\oplus\R^q, \quad \boldsymbol{x}_p=\sum_{i=0}^{p}x_i e_i,\ \underline{\boldsymbol{x}}_q=\sum_{i=p+1}^{p+q}x_i e_i.$$
Similarly, the generalized Cauchy--Riemann operator $D$ is split as
$$D=D_{\boldsymbol{x}_p} +D_{\underline{\boldsymbol{x}}_q}, \quad D_{\boldsymbol{x}_p} =\sum_{i=0}^{p}e_i\partial_{x_i}, \
D_{\underline{\boldsymbol{x}}_q} =\sum_{i=p+1}^{p+q}e_i\partial_{x_i}.$$
We also write
$$\overline D_{\boldsymbol{x}_p}=\partial_{x_0}-\sum_{j=1}^p e_j\partial_{x_j}.$$

Denote by $\mathbb{S}$ the sphere of unit $1$-vectors in $\mathbb R^q$, whose elements $(x_{p+1},\ldots, x_{p+q})$ are identified with $\underline{\boldsymbol{x}}_q=\sum_{i=p+1}^{p+q}x_i e_i$, i.e.
$$\mathbb{S}=\big\{\underline{\boldsymbol{x}}_q: \underline{\boldsymbol{x}}_q^2 =-1\big\}=\big\{\underline{\boldsymbol{x}}_q=\sum_{i=p+1}^{p+q}x_i e_i:\sum_{i=p+1}^{p+q}x_i^{2}=1\big\}.$$

Note that, for $\underline{\boldsymbol{x}}_q\neq0$, there exist  uniquely  $r\in \mathbb{R}^{+}=\{x\in \mathbb{R}: x>0\}$ and $\underline{\omega}\in \mathbb{S}$, such that $\underline{\boldsymbol{x}}_q=r\underline{\omega}$, more precisely
 $$r=|\underline{\boldsymbol{x}}_q|, \quad \underline{\omega}=\frac{\underline{\boldsymbol{x}}_q}{|\underline{\boldsymbol{x}}_q|}. $$
 When $\underline{\boldsymbol{x}}_q= 0$, set $r=0$ and $\underline{\omega}$ is not uniquely defined, since $x=\boldsymbol{x}_p+\underline{\omega} \cdot 0$ for every $\underline{\omega}\in \mathbb{S}$.

The closed upper half-space $\mathrm{H}_{\underline{\omega}}$ in $\mathbb{R}^{p+2}$ associated with $\underline{\omega}\in \mathbb{S}$ is defined by
$$\mathrm{H}_{\underline{\omega}}=\{\boldsymbol{x}_p+r\underline{\omega}, \boldsymbol{x}_p \in\R^{p+1}, r\geq0 \},$$
and it holds that
$$ \R^{p+q+1}=\bigcup_{\underline{\omega}\in \mathbb{S}} \mathrm{H}_{\underline{\omega}}, \quad \R^{p+1}=\bigcap_{\underline{\omega}\in \mathbb{S}} \mathrm{H}_{\underline{\omega}}.$$

The  concept of   partial-slice monogenic  functions can be introduced as follows.
\begin{definition}[Partial-slice monogenic functions]
 Let $\Omega$ be an open set in $\mathbb{R}^{n+1}$. A function $f :\Omega \rightarrow \mathbb{R}_{n}$ is called left  partial-slice monogenic of type $(p,q)$ if, for all $ \underline{\omega} \in \mathbb S$, its restriction $f_{\underline{\omega}}$ to
 $\Omega_{\underline{\omega}}:=\Omega\cap (\mathbb{R}^{p+1} \oplus \underline{\omega} \mathbb{R})\subseteq \mathbb{R}^{p+2}
$  has continuous partial derivatives and  satisfies
$$D_{(p,q)}f(x):=(D_{\boldsymbol{x}_p}+\underline{\omega}\partial_{r}) f_{\underline{\omega}}(\boldsymbol{x}_p+r\underline{\omega})=0,$$
for all $x=\boldsymbol{x}_p+r\underline{\omega} \in \Omega_{\underline{\omega}}$.
 \end{definition}
 To emphasize the underlying splitting $\R^{n+1}=\R^{p+1}\oplus\R^q$, we denote by $\mathcal{SM}_{(p,q)}(\Omega)$ (or $\mathcal{SM}_{(p,q)}^{L}(\Omega)$) the right Clifford module of all left partial-slice monogenic functions of type $(p,q)$ on $\Omega$, where $(p,q)$ ranges over all pairs of integers with $p\geq0$, $q\geq1$, and $p+q=n$. These functions were originally called \textit{generalized partial-slice monogenic functions} in \cite{Xu-Sabadini,Xu-Sabadini-3}, where the notation $\mathcal{GSM}(\Omega)$ was used.

For $(p,q)=(n-1,1)$,   $\mathcal{SM}_{(p,q)}(\Omega)$ reduces  to the class of  left   monogenic functions on $\Omega$ \cite{Brackx},   denoted by $\mathcal{M}(\Omega)$. For $(p,q)=(0,n)$, $\mathcal{SM}_{(p,q)}(\Omega)$ reduces  to the class of  left  slice monogenic functions on $\Omega$ \cite{Colombo-Sabadini-Struppa-09},   denoted by $\mathcal{SM}(\Omega)$.

Likewise, denote by $\mathcal{SM}_{(p,q)}^{R}(\Omega)$ the left Clifford module of  all right  partial-slice monogenic functions of type $(p,q)$ $f:\Omega  \rightarrow \mathbb{R}_{n}$   satisfying
$$f(x)D_{(p,q)}:={f_{\underline{\omega}} (\boldsymbol{x}_p+r\underline{\omega})D_{\boldsymbol{x}_p}}+ \partial_{r}f_{\underline{\omega}} (\boldsymbol{x}_p+r\underline{\omega})\underline{\omega}=0, \quad x=\boldsymbol{x}_p+r\underline{\omega} \in \Omega_{\underline{\omega}},$$
for all  $ \underline{\omega} \in \mathbb S$.

 Let us recall   Fueter variables and Fueter polynomials  in the setting of partial-slice monogenic functions.
\begin{definition}
 The   (left) Fueter variables   are defined as
 $$ z_{\ell}(x)=z_{\ell}^{L}(x)= z_{\ell}(\boldsymbol{x}_p+r\underline{\omega})= x_{\ell}+r \underline{\omega} e_\ell, \ \ell=0,1,\ldots,p.$$
Similarly, the  right  Fueter variables   are defined as
 $$ z_{\ell}^{R}(x)= z_{\ell}^{R}(\boldsymbol{x}_p+r\underline{\omega})=  x_{\ell}+r e_\ell  \underline{\omega},\ \ell=0,1,\ldots,p.$$
 \end{definition}

For $\mu=(\mu_0,\mu_1,\ldots,\mu_p)\in\mathbb{N}^{p+1}$, denote
$$|\mu|=\mu_0+\mu_1+\cdots+\mu_p,\quad \mu!=\mu_0!\ldots\mu_p!.$$
For $\mu\in\N^{p+1}$, write $\boldsymbol{x}_p^\mu=\prod_{j=0}^p x_j^{\mu_j}$ and $\partial^\mu=\partial_{\boldsymbol{x}_p}^\mu=\prod_{j=0}^p\partial_{x_j}^{\mu_j}$.
\begin{definition}[Fueter polynomials]\label{definition-Fueter}
For $\mu=(\mu_0,\ldots,\mu_p)\in\mathbb N^{p+1}$, let $\overrightarrow{\mu}=(j_1,\ldots,j_k)$ be the nondecreasing sequence in which each $\ell\in\{0,\ldots,p\}$ occurs exactly $\mu_\ell$ times, where $k=|\mu|$. Define
$$\mathcal{P}_{\mu}(x)=\frac{\mu!}{k!}\sum_{(i_1,i_2,\ldots,i_k)\in\sigma(\overrightarrow{\mu})}z_{i_1}z_{i_2}\cdots z_{i_k},$$
where the sum runs over the $\dfrac{k!}{\mu!}$ different permutations $\sigma(\overrightarrow{\mu})$ of $\overrightarrow{\mu}$. When $\mu=(0,\ldots,0)=\mathbf{0}$, we set $\mathcal{P}_{\mathbf{0}}(x)=1$; when there is at least one negative component in $\mu$, we set $\mathcal{P}_{\mu}(x)=0$.
\end{definition}
Compared with \cite[Definition 3.21]{Xu-Sabadini}, here we add the factor $\mu!$ in the definition of $\mathcal{P}_{\mu}$. Note that $\mathcal{P}_{\mu} \in\mathcal{SM}^{L}_{(p,q)}$ is not necessarily right partial-slice monogenic for $p>0$.
Similarly, we can define right Fueter polynomials $\mathcal{P}^{R}_{\mu}\in\mathcal{SM}^{R}_{(p,q)}$ when $z_{\ell}$ are replaced by $z_{\ell}^{R}$. Note that both  Fueter variables and  Fueter polynomials depend on   $(p,q)$, which is omitted from the notation for simplicity.

Based on Fueter polynomials,  partial-slice monogenic functions admit a Taylor expansion  \cite[Theorem 3.28]{Xu-Sabadini}.
\begin{theorem}\label{Taylor}
 For $0<R\leq\infty$, denote $B_R=\{x\in\R^{n+1}:|x|<R\}$. If $f\in\mathcal{SM}_{(p,q)}(B_R)$, then
$$f(x)=\sum_{k=0}^{\infty}\sum_{|\mu|=k}\mathcal P_\mu(x)\frac{\partial_{\boldsymbol{x}_p}^{\mu}f(0)}{\mu!},\qquad x\in B_R,$$
 where the series converges uniformly on compact subsets of $B_R$.
\end{theorem}

\begin{definition} \label{slice-domain}
 Let $\Omega$ be a domain in $\mathbb{R}^{n+1}$.

\textup{(i)}   $\Omega$ is called  slice domain if $\Omega\cap\mathbb R^{p+1}\neq\emptyset$  and $\Omega_{\underline{\omega}}$ is a domain in $\mathbb{R}^{p+2}$ for every  $\underline{\omega}\in \mathbb{S}$.

\textup{(ii)}  $\Omega$   is called  partially  symmetric with respect to $\mathbb R^{p+1}$  if, for   $\boldsymbol{x}_p\in\R^{p+1}, r \in \mathbb R^{+},$ and $ \underline{\omega}  \in \mathbb S$,
$$x=\boldsymbol{x}_p+r\underline{\omega} \in \Omega\Longrightarrow [x]:=\boldsymbol{x}_p+r \mathbb S=\{\boldsymbol{x}_p+r \underline{\omega}, \ \  \underline{\omega}\in \mathbb S\} \subseteq \Omega. $$
 \end{definition}

We recall the identity theorem for partial-slice monogenic functions \cite[Theorem 3.13]{Xu-Sabadini}.
\begin{theorem}[Identity theorem]
Let $\Omega\subseteq\mathbb R^{n+1}$ be a slice domain, and let $f,g:\Omega\to\mathbb R_{n}$ be partial-slice monogenic functions of type $(p,q)$. If there exist $\underline{\omega}\in\mathbb S$ and a  $(p+1)$-dimensional smooth submanifold $M\subset\Omega_{\underline{\omega}}$ such that $f=g$ on $M$, then $f\equiv g$ in $\Omega$.
\end{theorem}

The identity theorem for partial-slice monogenic  functions allows us to establish a Representation Formula \cite[Theorem 3.14]{Xu-Sabadini}.
\begin{theorem} [Representation Formula]
Let $\Omega\subseteq \mathbb{R}^{n+1}$ be a  partially symmetric slice domain and $f:\Omega\rightarrow \mathbb{R}_{n}$ be a  partial-slice monogenic function of type $(p,q)$.  Then, for any $\underline{\omega}\in \mathbb{S}$ and for $\boldsymbol{x}_p+r\underline{\omega} \in \Omega$,
$$f(\boldsymbol{x}_p+r \underline{\omega})=\frac{1}{2} (f(\boldsymbol{x}_p+r\underline{\eta} )+f(\boldsymbol{x}_p-r\underline{\eta}) )+
\frac{ 1}{2} \underline{\omega}\underline{\eta} (  f(\boldsymbol{x}_p-r\underline{\eta} )-f(\boldsymbol{x}_p+r\underline{\eta})),$$
for any $\underline{\eta}\in \mathbb{S}$.

Moreover, the following two functions do not depend on $\underline{\eta}$:
$$F_1(\boldsymbol{x}_p,r)=\frac{1}{2} (f(\boldsymbol{x}_p+r\underline{\eta} )+f(\boldsymbol{x}_p-r\underline{\eta} ) ),$$
$$F_2(\boldsymbol{x}_p,r)=\frac{ 1}{2}\underline{\eta}(  f(\boldsymbol{x}_p-r\underline{\eta} )-f(\boldsymbol{x}_p+r\underline{\eta})).$$
\end{theorem}

We introduce the kernel function \cite[Example 3.6]{Xu-Sabadini}.
\begin{example}
Let $\Omega=\mathbb{R}^{n+1}\setminus \{0\}$ and denote
$$E(x) := \frac{\overline{x}}{|x|^{p+2}}, \quad x \in\Omega.$$
Then $E\in \mathcal{SM}_{(p,q)}^{L}(\Omega) \cap{\mathcal{SM}}_{(p,q)}^{R}(\Omega).$
\end{example}

We shall also use the Weierstrass theorem from \cite[Lemma~4.6]{Xu-Sabadini-4}.
\begin{lemma}\label{Weierstrass}
Let $\{f_m\}_{m\in\N}$ be partial-slice monogenic functions on a partially symmetric slice domain $\Omega$. If $f_m$ converges uniformly on compact subsets of $\Omega$ to $f$, then $f\in\mathcal{SM}_{(p,q)}(\Omega)$.
\end{lemma}

 \subsection{Partial-slice functions}
We   recall  some basic properties of partial-slice functions, originally called  \textit{generalized partial-slice  functions}.

Let $D \subseteq \mathbb{R}^{p+2}$  be an open set, which is invariant under the reflection  of the $(p+2)$-th variable, i.e.
$$ \bx':=(\boldsymbol{x}_p,r) \in D \Longrightarrow   \bx_\diamond':=(\boldsymbol{x}_p,-r)  \in D.$$
The  \textit{partially symmetric completion} $ \Omega_{D}\subseteq\mathbb{R}^{p+q+1}$ of  $D$ is defined by
$$\Omega_{D}=\bigcup_{\underline{\omega} \in \mathbb{S}} \, \big \{\boldsymbol{x}_p+r\underline{\omega}\  : \ \exists \ \boldsymbol{x}_p \in \mathbb{R}^{p+1},\ \exists \ r\geq 0,\  \mathrm{s.t.} \ (\boldsymbol{x}_p,r)\in D \big\}.$$

By Definition  \ref{slice-domain}, it holds that an open set  $\Omega \subseteq \mathbb{R}^{p+q+1}$ is partially symmetric if and only if $\Omega=\Omega_{D}$ for some open set  $D \subseteq\mathbb{R}^{p+2}$.
\begin{definition}
Let $D\subseteq \mathbb{R}^{p+2}$ be  an open set, invariant under the reflection  of the $(p+2)$-th variable.
A function $f=\mathcal I(F): \Omega_D\longrightarrow  \mathbb{R}_{n}$ of the form
  \begin{equation*}
  f(\boldsymbol{x}_p+r\underline{\omega})=F_1(\bx')+\underline{\omega} F_2(\bx'), \qquad   \bx=\boldsymbol{x}_p+r\underline{\omega}   \in \Omega_{D},
  \end{equation*}
 where the $\mathbb{R}_{n} $-valued components $F_1, F_2$ of  $F=(F_1, F_2)$  satisfy
 \begin{equation*}
 F_1(\bx_{\diamond}')= F_1(\bx'), \qquad  F_2(\bx_{\diamond}')=-F_2(\bx'), \qquad  \bx' \in D,  \end{equation*}
is called a (left) partial-slice function of type $(p,q)$.
\end{definition}

For a partially symmetric  open set $\Omega$, denote by $\mathcal S_{(p,q)}(\Omega)$ the set of partial-slice functions of type $(p,q)$ on $\Omega$. When $(p,q)=(0,n)$, $\mathcal S_{(p,q)}(\Omega)$ reduces to the space of slice functions (also called axial functions), denoted by $\mathcal S(\Omega)$.

Let $f=F_1+\underline{\omega}F_2\in\mathcal S_{(p,q)}(\Omega)$. Then we have the representation formula
\begin{equation}\label{Representation-partial-slice}
f(\boldsymbol{x}_p+r\underline{\omega})=\frac{1}{2}(1-\underline{\omega}\underline{\eta})f(\boldsymbol{x}_p+r\underline{\eta})+\frac{1}{2}(1+\underline{\omega}\underline{\eta})f(\boldsymbol{x}_p-r\underline{\eta}).
\end{equation}

Denote $\mathcal M_{(p,q)}(\Omega):=\mathcal M(\Omega)\cap\mathcal S_{(p,q)}(\Omega)$. If $f$ is continuously differentiable, then $f\in\mathcal M_{(p,q)}(\Omega)$ is equivalent to the Vekua system (see \cite[Lemma 3.2 and Remark 3.3]{Xu-Sabadini-2})
$$D_{\boldsymbol{x}_p}F_1-\partial_rF_2=\frac{q-1}{r}F_2,\qquad \overline{D}_{\boldsymbol{x}_p}F_2+\partial_rF_1=0,$$
while $f\in\mathcal{SM}_{(p,q)}(\Omega)$ is equivalent to the generalized Cauchy--Riemann equations
$$D_{\boldsymbol{x}_p}F_1-\partial_rF_2=0,\qquad \overline{D}_{\boldsymbol{x}_p}F_2+\partial_rF_1=0.$$

\section{Kelvin polynomials and Taylor series}
Denote by $\mathbb R_n[x_0,\ldots,x_n]_k$ the space of homogeneous $\mathbb R_n$-valued polynomials of degree $k$ in the real variables $x_0,\ldots,x_n$. For simplicity, we write $\mathbb R_n[x]_k:=\mathbb R_n[x_0,\ldots,x_n]_k$ and similarly $\mathbb R_n[\boldsymbol{x}_p]_k:=\mathbb R_n[x_0,\ldots,x_p]_k$.

Define
$$\mathscr P_k^{p,q}=\mathbb R_n[x]_k\cap\mathcal{SM}_{(p,q)}(\mathbb R^{n+1}),$$
and
$$ \mathscr A_k^{p,q}=\mathbb R_n[x]_k\cap\mathcal M_{(p,q)}(\mathbb R^{n+1}).$$

Now we recall CK-extension and generalized CK-extensions from \cite[Theorems 4.2 and 4.6]{Xu-Sabadini-2}, which will be used in the sequel.
\begin{theorem}[CK-extension]\label{slice-Cauchy-Kovalevsky-extension}
Let   $\Omega_{0}$ be a domain in  $\mathbb{R}^{p+1}$ and  $f_{0}: \Omega_{0}  \to \R_n$ be a real analytic function.  Then there exists a function, called  CK-extension,  given by
\begin{equation*}
\CK[f_{0}](x)= \exp (\underline{\boldsymbol{x}}_q D_{\boldsymbol{x}_p} ) f_{0}(\boldsymbol{x}_p)
=\sum_{k=0}^{+\infty} \frac{1}{k!}( \underline{\boldsymbol{x}}_q D_{\boldsymbol{x}_p})^{k}f_{0}(\boldsymbol{x}_p), \quad x=\boldsymbol{x}_p+ \underline{\boldsymbol{x}}_q,
\end{equation*}
which is partial-slice monogenic of type $(p,q)$ in a  partially symmetric slice domain $\Omega \subseteq  \mathbb{R}^{n+1}$ with $\Omega_{0} \subset \Omega$.\end{theorem}
Write $\Delta_p=\sum_{j=0}^{p}\partial_{x_j}^2$ for the Laplacian in the variable $\boldsymbol{x}_p\in \mathbb{R}^{p+1}$.
\begin{theorem}[generalized CK-extension]\label{generalized-CK-extension}
Let $\Omega_{0}\subseteq \mathbb{R}^{p+1}$ be a domain and  $f_{0}: \Omega_{0}  \to \R_n$ be a real analytic function. Then there exists  a unique sequence of real analytic functions  $\{f_{k}(\boldsymbol{x}_p)\}_{k=1}^{\infty} $ such that the series
\begin{equation*}
f(\bx) =\GCK[f_{0}](\bx)= \sum_{k=0}^{+\infty} \underline{\boldsymbol{x}}_q^{k}f_{k}(\boldsymbol{x}_p) \end{equation*}
is convergent in a partially symmetric  slice domain $\Omega \subseteq  \mathbb{R}^{n+1}$ with $\Omega_{0} \subset \Omega$, and its sum $f$ is monogenic in $\Omega$ and  is called the generalized CK-extension of $f_0$.   Furthermore,    $f$ can be written in a formal way as
\begin{equation*}
 f(\bx) =\Gamma(\frac{q}{2})( \frac{r\sqrt{\Delta_p}}{2})^{-\frac{q}{2}} \big[ \frac{r\sqrt{\Delta_p}}{2} J_{\frac{q}{2}-1}(r\sqrt{\Delta_p}) + \frac{\underline{\boldsymbol{x}}_qD_{\boldsymbol{x}_p}}{2} J_{\frac{q}{2}}(r\sqrt{\Delta_p}) \big] f_{0}(\boldsymbol{x}_p), \end{equation*}
where $r=|\underline{\boldsymbol{x}}_q|$, $\sqrt{\Delta_p}$ denotes the square root of the Laplacian $\Delta_p$ (of which only even powers
occur in the resulting series),   and $J_\nu$ is the Bessel function of the first kind of order $\nu$, given by
$$J_\nu(x)= \sum_{k=0}^{+\infty}\frac{(-1)^{k}(x/2)^{\nu+2k}}{k!\Gamma(\nu+k+1)}.$$
\end{theorem}

For $\alpha\in\R$, the Pochhammer symbol $(\alpha)_k$ is defined by $(\alpha)_0:=1$ and $(\alpha)_k:=\alpha(\alpha+1)\cdots(\alpha+k-1)$ for $k\geq1$.
For a polynomial $a \in \mathbb R_n[\boldsymbol{x}_p]_k$,   Theorems~\ref{slice-Cauchy-Kovalevsky-extension} and~\ref{generalized-CK-extension} give, respectively,
\begin{align}
\CK[a](x)&=\sum_{j\ge0}\frac{r^{2j}}{(2j)!}(-\Delta_p)^ja(\boldsymbol{x}_p)+\underline{\omega}\sum_{j\ge0}
\frac{r^{2j+1}}{(2j+1)!}D_{\boldsymbol{x}_p}(-\Delta_p)^ja(\boldsymbol{x}_p),\label{ck}\\
\GCK[a](x)&=\sum_{j\ge0}\frac{r^{2j}(-\Delta_p)^ja(\boldsymbol{x}_p)}{4^j j!(q/2)_j}+\underline{\omega}\sum_{j\ge0}\frac{r^{2j+1}D_{\boldsymbol{x}_p}(-\Delta_p)^ja(\boldsymbol{x}_p)}{2\cdot4^j j!(q/2)_{j+1}}.\label{gck}
\end{align}

For later use,   we denote the  restriction of $f$ to  $r=0$ by $\operatorname{Tr}f=f|_{r=0}$. By Theorems~\ref{slice-Cauchy-Kovalevsky-extension} and~\ref{generalized-CK-extension}, the extensions $\CK[a]$ and $\GCK[a]$ are polynomials and uniquely determined by their  restrictions  and belong to the partial-slice monogenic and monogenic classes, respectively; see also \cite[Theorem~3.19]{Xu-Sabadini} and \cite[Theorem~4.6]{Xu-Sabadini-2}. The first components in (\ref{ck}) and (\ref{gck}) are even in $r$, and the second components are odd.
 Furthermore, both extensions preserve homogeneous degree. Therefore $\operatorname{Tr}$ is a bijection from each of $\mathscr P_k^{p,q}$ and $\mathscr A_k^{p,q}$ onto the $\R_n$-valued homogeneous polynomials of degree $k$ in $x_0,\ldots,x_p$, with inverses $\CK$ and $\GCK$, respectively, by Theorems~\ref{slice-Cauchy-Kovalevsky-extension} and~\ref{generalized-CK-extension}. Since
\[\#\{\mu\in\N^{p+1}:|\mu|=k\}=\binom{k+p}{p},\qquad \dim_{\R}\R_n=2^n,\]
we obtain
\begin{equation}\label{dimensions} \dim_{\R}\mathscr P_k^{p,q}=\dim_{\R}\mathscr A_k^{p,q}=2^n\binom{k+p}{p}.\end{equation}

We recall the CK--GCK intertwining formula for the  Fueter--Sce mapping from \cite[Theorem~4.7]{Xu-Sabadini-2}, using the notation of the present paper.
\begin{theorem}\label{thm:ampa-fueter-ck-gck}
Let $\Omega\subseteq\R^{n+1}$ be a partially symmetric slice domain, let $\Omega_0=\Omega\cap\R^{p+1}, f\in\mathcal{SM}_{(p,q)}(\Omega)$, and write
$$f(x)=F_1(\boldsymbol{x}_p,r)+\underline{\omega}F_2(\boldsymbol{x}_p,r),\qquad x=\boldsymbol{x}_p+r\underline{\omega}.$$
For odd $q=2N+1$,   we have
\begin{equation}\label{ck-fueter}
(-\Delta)^Nf=\kappa_q\GCK\left[\Delta_p^N(f|_{\Omega_0})\right],\qquad \kappa_q:=\frac{(2N)!!}{(2N-1)!!},\qquad 0!!=(-1)!!=1.
\end{equation}
Moreover, the following diagram commutes:
$$\xymatrix@C=55pt@R=36pt{
\mathcal A(\Omega_0)\ar[r]^{\CK}\ar[d]_{\kappa_q \Delta_p^N}
&\mathcal{SM}_{(p,q)}(\Omega)\ar[d]^{(-\Delta)^N}\\
\mathscr H_{p,q}(\Omega)\ar[r]_{\GCK} \
& \mathcal M_{(p,q)}(\Omega).
}$$
where $\mathcal A(\Omega_0)$ denotes the space of $\R_n$-valued real analytic functions on $\Omega_0$ admitting unique partial-slice monogenic extensions to $\Omega$, and
\begin{equation}\label{GCK-trace}
\mathscr H_{p,q}(\Omega)=\operatorname{Tr}\bigl(\mathcal M_{(p,q)}(\Omega)\bigr),\qquad \operatorname{Tr}g=g|_{\Omega_0}.
\end{equation}
\end{theorem}
\begin{proof}Let $f=\CK[f_0]\in\mathcal{SM}_{(p,q)}(\Omega)$ with $f_0\in\mathcal A(\Omega_0)$. By \cite[Theorem~3.8]{Xu-Sabadini-2}, $g:=(-\Delta)^Nf\in\mathcal M_{(p,q)}(\Omega)$. Moreover, \cite[Theorem~4.7]{Xu-Sabadini-2} gives
$$g=\kappa_q\GCK[\Delta_p^Nf_0].$$
Hence $g|_{\Omega_0}=\kappa_q\Delta_p^N f_0 \in\mathscr H_{p,q}(\Omega)$, and the diagram commutes. The proof is complete.
\end{proof}

For $\mu\in\N^{p+1}$ and $\lambda \geq0$, set
\begin{equation}\label{Cauchy-kernel}
K_\lambda(x)=\frac{\overline{x}}{|x|^{\lambda+2}},\qquad
T_\mu^{(\lambda)}(x)=\frac{(-1)^{|\mu|}}{\mu!}\partial^\mu K_\lambda(x),\quad x\ne0,
\end{equation}
where derivatives act in the first $p+1$ real coordinates.

For $\lambda\geq0$, define the (left) Kelvin transform of an $\mathbb R_n$-valued function $f$ on $\Omega\subseteq \R^{n+1}$ as
$$\mathcal I_\lambda f(x)=K_\lambda(x)f(x^{-1}),\qquad x^{-1}\in \Omega.$$
An early use of Kelvin  transforms in quaternionic analysis  can be found in the work of Sudbery \cite{Sudbery}.
\begin{lemma}\label{kelvin}
Fix $p\in\{0,1,\ldots, n-1\}$ and $q=n-p$.  The operator $\mathcal I_p$ preserves left partial-slice monogenicity of type $(p,q)$  and $\mathcal I_{n-1}$ preserves left monogenicity. For $\lambda\in\{p,n-1\}$, both $\mathcal I_\lambda$ preserve the partial-slice structure of type $(p,q)$ and satisfy $\mathcal I_\lambda^2=\mathrm{Id}$.
\end{lemma}
\begin{proof}
The transform $\mathcal I_{n-1}$ is the classical Kelvin transform in dimension $n+1$, which   preserves monogenicity; see \cite[p. 155]{DSS}.
On each fixed partial-slice $\R^{p+1}+\R\underline{\omega}$, $\mathcal I_p$ is the  Kelvin transform in dimension $p+2$.  Hence $\mathcal I_p$ preserves left partial-slice monogenicity of type $(p,q)$, see \cite[Theorem 6.3]{Xu-Sabadini}.

Let $f(\bx)=F_1(\bx')+\underline{\omega}F_2(\bx')\in\mathcal{S}_{(p,q)}(\Omega)$, where $\bx=\boldsymbol{x}_p+r\underline{\omega}$ and $\bx'=(\boldsymbol{x}_p,r)$. Since
$$\bx^{-1}=\frac{\overline{\boldsymbol{x}}_p-r\underline{\omega}}{|\bx|^2},\qquad (\bx^{-1})'=\left(\frac{\overline{\boldsymbol{x}}_p}{|\bx|^2},\frac{r}{|\bx|^2}\right),$$
the even-oddness  of $F_1,F_2$ gives
$$f(\bx^{-1})=F_1((\bx^{-1})')-\underline{\omega}F_2((\bx^{-1})').$$
Using $\underline{\omega}\overline{\boldsymbol{x}}_p=\boldsymbol{x}_p\underline{\omega}$ and $\underline{\omega}^2=-1$, we obtain
$$\begin{aligned}
\mathcal I_\lambda f(\bx)=|\bx|^{-\lambda-2}\big[&\overline{\boldsymbol{x}}_p F_1((\bx^{-1})')-rF_2((\bx^{-1})')\\
&+\underline{\omega}\big(-\boldsymbol{x}_p F_2((\bx^{-1})')-rF_1((\bx^{-1})')\big)\big].
\end{aligned}$$
The first component is even in $r$, and the second is odd in $r$; hence $\mathcal I_\lambda f$ preserves the partial-slice structure of type $(p,q)$. Finally, $\mathcal I_\lambda^2 f=f$ holds from
$$K_\lambda(\bx)K_\lambda(\bx^{-1})=1.$$
The proof is complete.
\end{proof}
Now we can give the bases of polynomial spaces $\mathscr P_k^{p,q}$ and $\mathscr A_k^{p,q}$ as follows.
\begin{theorem}[Bases of Kelvin polynomials]\label{bases}
For $\lambda\in\{p,n-1\}$ and $\mu\in\N^{p+1}$, let $P_\mu^{(\lambda)}:=\mathcal I_\lambda T_\mu^{(\lambda)}$.   For every $k\in\N$, the families $\{P_\mu^{(p)}:|\mu|=k\}$ and $\{P_\mu^{(n-1)}:|\mu|=k\}$ are right $\R_n$-bases of $\mathscr P_k^{p,q}$ and $\mathscr A_k^{p,q}$, respectively.
\end{theorem}
\begin{proof} Let $\lambda\in\{p,n-1\}$, $x\ne0$ and $\boldsymbol t=\sum_{j=0}^pt_je_j$. Taylor expansion at $\boldsymbol t=0$ gives
\[\begin{aligned}
K_\lambda(x^{-1}-\boldsymbol t)
&=\sum_{\mu\in\mathbb N^{p+1}}\frac{1}{\mu!}\left.\partial_t^\mu K_\lambda(x^{-1}-\boldsymbol t)\right|_{\boldsymbol t=0}t^\mu\\
&=\sum_{\mu\in\mathbb N^{p+1}}\frac{(-1)^{|\mu|}}{\mu!}(\partial^\mu K_\lambda)(x^{-1})t^\mu\\
&=\sum_{\mu\in\mathbb N^{p+1}}T_\mu^{(\lambda)}(x^{-1})t^\mu.
\end{aligned}\]
Multiplying by $K_\lambda(x)$ on the left gives
\[\begin{aligned}
\sum_\mu P_\mu^{(\lambda)}(x)t^\mu
&=K_\lambda(x)K_\lambda(x^{-1}-\boldsymbol t)\\
&=\frac{\overline{x}}{|x|^{\lambda+2}}\frac{x/|x|^2-\overline{\boldsymbol t}}{|x^{-1}-\boldsymbol t|^{\lambda+2}}\\
&=\frac{1-\overline{x}\overline{\boldsymbol t}}{\bigl(|x|^2|x^{-1}-\boldsymbol t|^2\bigr)^{(\lambda+2)/2}}.
\end{aligned}\]
Substituting
\[|x|^2|x^{-1}-\boldsymbol t|^2=1-2\langle\overline{x},\boldsymbol t\rangle+|x|^2|\boldsymbol t|^2\]
into the denominator gives, near $\boldsymbol t=0$,
\begin{equation}\label{generating} \sum_\mu P_\mu^{(\lambda)}(x)t^\mu=(1-\overline{x}\overline{\boldsymbol t})\bigl(1-2\langle\overline{x},\boldsymbol t\rangle+|x|^2|\boldsymbol t|^2\bigr)^{-(\lambda+2)/2}.\end{equation}
Expanding the right-hand side by the binomial formula yields
\[(1-\overline{x}\overline{\boldsymbol t})\sum_{h=0}^{\infty}\frac{((\lambda+2)/2)_h}{h!}\bigl(2\langle\overline{x},\boldsymbol t\rangle-|x|^2|\boldsymbol t|^2\bigr)^h.\]
Each monomial in the expansion has the same total degree in $x$ and $\boldsymbol t$. For $|\mu|=k$, only terms with $h\leq k$ contribute to the coefficient of $t^\mu$. This coefficient is therefore a finite sum of homogeneous polynomials of degree $k$ in $x$. Comparing coefficients in \eqref{generating}, we conclude that $P_\mu^{(\lambda)}$ extends to a homogeneous polynomial of degree $k$.
Hence, by Lemma \ref{kelvin} and preservation of partial-slice structure under  derivatives $\partial^\mu$ with $\mu\in\N^{p+1}$, we  have
\[P_\mu^{(p)}\in\mathscr P_k^{p,q},\qquad P_\mu^{(n-1)}\in\mathscr A_k^{p,q}.\]

Let us prove the right $\R_n$-linear independence of $\{P_\mu^{(\lambda)}:|\mu|=k\}$. Suppose that
$$\sum_{|\mu|=k}P_\mu^{(\lambda)}(x)a_\mu=0.$$
Since $\mathcal I_\lambda^2=\mathrm{Id}$, we obtain
$$\sum_{|\mu|=k}T_\mu^{(\lambda)}(x)a_\mu=0,\qquad x\ne0.$$

Write $z=\sum_{j=0}^p z_je_j$ and set $g(z)=(1+|z|^2)^{-(\lambda+2)/2}$. By the definition of $K_\lambda$, we have
$$K_\lambda(z+e_{p+1})-K_\lambda(z-e_{p+1})=-2e_{p+1}g(z).$$
Evaluating $\sum_{|\mu|=k}T_\mu^{(\lambda)}(x)a_\mu=0$ at $x=z+e_{p+1}$ and $x=z-e_{p+1}$, and subtracting, gives
$$-2e_{p+1}\sum_{|\mu|=k}\frac{(-1)^k}{\mu!}(\partial^\mu g)(z)a_\mu=0.$$
Since $e_{p+1}$ is invertible, it follows that
\begin{equation}\label{sum-zero}
\sum_{|\mu|=k}\frac{1}{\mu!}(\partial^\mu g)(z)a_\mu=0,\qquad z\in\mathbb R^{p+1}.\end{equation}

For every multi-index $\alpha\in\N^{p+1}$, there exists a constant $C_{\lambda,\alpha}>0$ such that
\begin{equation}\label{g-estimate}
|\partial^\alpha g(z)|\leq C_{\lambda,\alpha}(1+|z|)^{-\lambda-2-|\alpha|},\qquad z\in\mathbb R^{p+1}.\end{equation}

Fix $\nu\in\N^{p+1}$ with $|\nu|=k$. Multiplying the identity (\ref{sum-zero}) by $z^\nu$ and integrating over $\R^{p+1}$ gives
$$0=\sum_{|\mu|=k}\frac{1}{\mu!}\left(\int_{\R^{p+1}}z^\nu(\partial^\mu g)(z)\,dz\right)a_\mu,$$
where the integrals are absolutely convergent by (\ref{g-estimate}).

Integrating by parts $k$ times over $B_R=\{z\in\R^{p+1}:|z|<R\}$, with $R\ge1$, and using (\ref{g-estimate}), we see that the absolute value of each boundary term is bounded by a constant times
$$\begin{aligned}
\int_{\partial B_R}|\partial^\alpha z^\nu|\,|\partial^\gamma g(z)|\,dS(z)
&\leq CR^{k-|\alpha|}R^{-\lambda-2-|\gamma|}R^p\\
&=CR^{p-\lambda-1},
\end{aligned}$$
where $|\alpha|+|\gamma|=k-1$. Thus,
$$\int_{B_R}z^\nu(\partial^\mu g)(z)\,dz=(-1)^k\int_{B_R}(\partial^\mu z^\nu)g(z)\,dz+O(R^{p-\lambda-1}).$$
Since $\lambda\ge p$ and both volume integrals are absolutely convergent by (\ref{g-estimate}), letting $R\to\infty$ yields
$$\begin{aligned}
\int_{\R^{p+1}}z^\nu(\partial^\mu g)(z)\,dz
&=(-1)^k\int_{\R^{p+1}}(\partial^\mu z^\nu)g(z)\,dz\\
&=(-1)^k\mu!\delta_{\mu\nu}\int_{\R^{p+1}}g(z)\,dz,
\end{aligned}$$
where we have used $\partial^\mu z^\nu=\mu!\delta_{\mu\nu}$ for $|\mu|=|\nu|=k$. Consequently,
$$0=(-1)^k\left(\int_{\R^{p+1}}g(z)\,dz\right)a_\nu.$$
Since $g(z)>0$ and $\lambda\ge p$, we have
$$0<\int_{\R^{p+1}}g(z)\,dz<\infty.$$
It follows that $a_\nu=0$ for all $\nu\in\N^{p+1}$ with $|\nu|=k$, which shows that the family $\{P_\mu^{(\lambda)}:|\mu|=k\}$ is right $\R_n$-linearly independent.

Finally, by \eqref{dimensions}, we have
$$\dim_\R\mathscr P_k^{p,q}=\dim_\R\mathscr A_k^{p,q}=2^n\binom{k+p}{p}.$$
Since both families $\{P_\mu^{(p)}:|\mu|=k\}$ and $\{P_\mu^{(n-1)}:|\mu|=k\}$ are right $\R_n$-linearly independent and consist of $\binom{k+p}{p}$ elements, they are right $\R_n$-bases of $\mathscr P_k^{p,q}$ and $\mathscr A_k^{p,q}$, respectively.
The proof is complete.
\end{proof}

In view of Theorem~\ref{bases}, we call $P_\mu^{(\lambda)}$  Kelvin polynomials for $\lambda\in\{p,n-1\}$.
\begin{proposition} (\cite[Proposition 3.23]{Xu-Sabadini})
For $\mu\in\mathbb N^{p+1}$, we have $$\CK[\boldsymbol{x}_p^\mu](x)=\mathcal{P}_{\mu}(x),$$
where $\mathcal{P}_{\mu}$ are Fueter polynomials defined by Definition \ref{definition-Fueter}.
\end{proposition}
 For $p=0$, we have
$$P_{k}^{(0)}(x)=\CK[x_0^k](x)=x^k,\qquad k\ge0.$$
However, the Kelvin polynomials and  Fueter polynomials differ in general when $p>0$.
\begin{remark}
The generating identity \eqref{generating} gives explicit formulas for the Kelvin polynomials. Let $p>0$. For $\lambda\in\{p,n-1\}$, setting $t_1=\cdots=t_p=0$ in \eqref{generating} yields
\[
\begin{aligned}
\sum_{k=0}^\infty P_{(k,0,\ldots,0)}^{(\lambda)}(x)t_0^k
&=(1-\overline{x}t_0)(1-2x_0t_0+|x|^2t_0^2)^{-(\lambda+2)/2}\\
&=1+\bigl((\lambda+2)x_0-\overline{x}\bigr)t_0\\
&\quad+\frac{\lambda+2}{2}\bigl((\lambda+4)x_0^2-|x|^2-2x_0\overline{x}\bigr)t_0^2+O(t_0^3).
\end{aligned}
\]
Comparing coefficients of $t_0$ and $t_0^2$ gives
\[
\begin{aligned}
P_{(1,0,\ldots,0)}^{(\lambda)}(x)&=(\lambda+2)x_0-\overline{x},\\
P_{(2,0,\ldots,0)}^{(\lambda)}(x)&=\frac{\lambda+2}{2}\bigl((\lambda+4)x_0^2-|x|^2-2x_0\overline{x}\bigr).
\end{aligned}
\]
For $1\le j\le p$, let $\varepsilon_j\in\mathbb N^{p+1}$ be the multi-index
whose $j$th coordinate is $1$ and whose other coordinates are $0$. Differentiating \eqref{generating} with respect to $t_j$ at $\boldsymbol t=0$ gives
\[
P_{\varepsilon_j}^{(\lambda)}(x)=\overline{x}e_j-(\lambda+2)x_j.
\]
On the other hand, \eqref{ck} gives
\[
\CK[x_0](x)=x_0+\underline{\boldsymbol{x}}_q,\qquad
\CK[x_0^2](x)=x_0^2-|\underline{\boldsymbol{x}}_q|^2+2x_0\underline{\boldsymbol{x}}_q.
\]
In particular,
$$P_{(1,0,\ldots,0)}^{(p)}(x)-\CK[x_0](x)=(p-1)x_0+\boldsymbol{x}_p.$$
Thus, $P_{(1,0,\ldots,0)}^{(p)}$ and $\CK[x_0]$ are distinct when $p>0$.
\end{remark}

In the slice monogenic case $(p,q)=(0,n)$, the following identities recover the classical correspondence between monogenic
 monomials and generalized CK-extensions; see \cite[Proposition 4.6]{De-Diki-Adan}.
\begin{corollary}\label{recovery}
Let   $k\in\N$. Then
\begin{equation}\label{eq:pzero-gegenbauer}
P_k^{(n-1)}(x)=\sum_{j=0}^k\frac{\bigl(\frac{n+1}{2}\bigr)_{k-j}\bigl(\frac{n-1}{2}\bigr)_j}{(k-j)!j!}\,x^{k-j}\overline{x}^{\,j},
\end{equation}
and
\begin{equation}\label{pzero-gck}
P_k^{(n-1)}=\frac{(n)_k}{k!}\GCK[x_0^k].
\end{equation}
\end{corollary}
\begin{proof}
For $t\in\R$ with $|t||x|<1$, \eqref{generating} gives
$$\begin{aligned}
\sum_{k\ge0}P_k^{(n-1)}(x)t^k
&=(1-\overline{x}t)(1-2x_0t+|x|^2t^2)^{-(n+1)/2}\\
&=(1-xt)^{-(n+1)/2}(1-\overline{x}t)^{-(n-1)/2}.
\end{aligned}$$
Expanding gives \eqref{eq:pzero-gegenbauer}. On the real axis, it holds that
$$P_k^{(n-1)}(x_0)=\frac{(n)_k}{k!}x_0^k,$$
so uniqueness of the GCK-extension in Theorem~\ref{generalized-CK-extension} gives \eqref{pzero-gck}. The proof is complete.
\end{proof}

For $d\in \mathbb{N}\setminus \{0\}$ and $r>0$, write $B_r=\{x\in\R^d:|x|<r\}$ and $\mathbb S^{d-1}=\{x\in\R^d:|x|=1\}$, with the ambient dimension understood from the context. For a continuous $\R_n$-valued function $f$ on a set $E$, write $\|f\|_{L^\infty(E)}=\sup_{x\in E}|f(x)|$. For $h\in\N$, a compact set $K\subset\R^d$, and an $\R_n$-valued function $f$ of class $C^h$ on a neighborhood of $K$, we write
\begin{equation}\label{eq:C-h-norm}
\|f\|_{C^h(K)}=\max_{|\nu|\le h}\|\partial^\nu f\|_{L^\infty(K)},\qquad \nu\in\N^d.
\end{equation}
Now we  prove a Bernstein inequality for homogeneous Clifford-valued polynomials, which will be used to control derivative series and the CK-extension estimates.
\begin{lemma}[Two-radius Bernstein inequality]\label{lem:bernstein-homogeneous}
Let $d\in \mathbb{N}\setminus \{0\}$.
Let $H_k:\R^d\to\R_n$ be a homogeneous polynomial of degree $k\in\N$. For every $\nu\in\N^d$ with $h=|\nu|$ and every $0<r\le s$, if $h\le k$, then
\begin{equation}\label{eq:bernstein-two-radii}
\|\partial^\nu H_k\|_{L^\infty(\overline B_r)}\le C_{d,\nu}s^{-h}(1+k)^h\left(\frac rs\right)^{k-h}\|H_k\|_{L^\infty(\overline B_s)}.
\end{equation}
For $k<h$, one has $\partial^\nu H_k=0$.
\end{lemma}
\begin{proof}
By scaling, it suffices to consider $s=1$. Put $M_k=\|H_k\|_{L^\infty(\mathbb S^{d-1})}$. Let $(\R_n)^*=\operatorname{Hom}_{\R}(\R_n,\R)$ be the real dual space of $\R_n$, equipped with the operator norm
\[\|\ell\|:=\sup_{|a|\le1}|\ell(a)|,\qquad \ell\in(\R_n)^*.\]
Assume first $d\ge2$. For $x,v\in\mathbb S^{d-1}$ with $x\cdot v=0$ and $\ell\in(\R_n)^*$ with $\|\ell\|\le1$, set
\[
\varphi_\ell(t)=\ell\bigl(H_k(x\cos t+v\sin t)\bigr).
\]
Since $\varphi_\ell$ is a real trigonometric polynomial of degree at most $k$, we have
\[
\|\varphi_\ell\|_\infty:=\sup_{t\in\R}|\varphi_\ell(t)|\le M_k.
\]
Writing $\partial_v=v\cdot\nabla$, the trigonometric Bernstein inequality gives
\[
\bigl|\ell(\partial_vH_k(x))\bigr|=|\varphi_\ell'(0)|\le\|\varphi_\ell'\|_\infty\le k\|\varphi_\ell\|_\infty\le kM_k.
\]
Taking the supremum over $\|\ell\|\le1$ yields
\[
|\partial_vH_k(x)|=\sup_{\|\ell\|\le1}|\ell(\partial_vH_k(x))|\le kM_k,\qquad v\perp x,\quad |v|=1.
\]
By Euler's identity and the decomposition of any unit vector $u$,
\[
\partial_xH_k(x)=\sum_{j=1}^d x_j\partial_{x_j}H_k(x)=kH_k(x),\qquad u=(u\cdot x)x+u_T,\quad u_T\perp x,
\]
we obtain, omitting the tangential term when $u_T=0$,
\[
\begin{aligned}
|\partial_uH_k(x)|&\le |u\cdot x|\,|\partial_xH_k(x)|+|u_T|\,|\partial_{u_T/|u_T|}H_k(x)|\\
&\le kM_k\bigl(|u\cdot x|+|u_T|\bigr)\le\sqrt2\,kM_k.
\end{aligned}
\]
For $k\ge1$ and $y=tx$, with $0<t\le1$ and $x\in\mathbb S^{d-1}$, the homogeneity of $\partial_uH_k$ gives
\[
|\partial_uH_k(y)|=t^{k-1}|\partial_uH_k(x)|\le\sqrt2\,kM_k.
\]
The estimate extends to $y=0$ by continuity. For $d=1$, the same conclusion follows from $H_k(x)=x^kH_k(1)$, while the case $k=0$ is trivial. Thus,
\begin{equation}\label{eq:bernstein-first-order-ball}
\|\partial_uH_k\|_{L^\infty(\overline B_1)}\le\sqrt2\,k\|H_k\|_{L^\infty(\overline B_1)},\qquad |u|=1.
\end{equation}
Since $\partial^\alpha H_k$ is homogeneous of degree $k-|\alpha|$, successive applications of \eqref{eq:bernstein-first-order-ball} give, for $h=|\nu|\le k$,
\begin{equation}\label{eq:bernstein-unit-ball}
\begin{aligned}
\|\partial^\nu H_k\|_{L^\infty(\overline B_1)}&\le(\sqrt2)^h\prod_{j=0}^{h-1}(k-j)\|H_k\|_{L^\infty(\overline B_1)}\\
&\le 2^{h/2}(1+k)^h\|H_k\|_{L^\infty(\overline B_1)}.
\end{aligned}
\end{equation}
If $k<h$, then $\partial^\nu H_k=0$. For $h\le k$, by homogeneity,
\[
H_k(sx)=s^kH_k(x),\qquad (\partial^\nu H_k)(sx)=s^{k-h}(\partial^\nu H_k)(x),
\]
we have
\[
\|\partial^\nu H_k\|_{L^\infty(\overline B_r)}=\left(\frac rs\right)^{k-h}\|\partial^\nu H_k\|_{L^\infty(\overline B_s)},\qquad 0<r\le s.
\]
Hence, \eqref{eq:bernstein-unit-ball} yields \eqref{eq:bernstein-two-radii}:
\[
\|\partial^\nu H_k\|_{L^\infty(\overline B_r)}\le2^{h/2}s^{-h}(1+k)^h\left(\frac rs\right)^{k-h}\|H_k\|_{L^\infty(\overline B_s)}.
\]

The proof is complete.
\end{proof}

By Lemma~\ref{lem:bernstein-homogeneous}, we establish a convergence criterion for series of homogeneous polynomials.
\begin{proposition}\label{prop:homogeneous-series}
Let $d\in\mathbb{N}\setminus\{0\}$ and let $(H_k)_{k\ge0}$ be a sequence of $\R_n$-valued homogeneous polynomials on $\R^d$, with $H_k$ of degree $k$. Suppose that for some $\rho>0$ and $M,\beta\ge0$,
$$\|H_k\|_{L^\infty(\mathbb S^{d-1})}\le M(1+k)^\beta\rho^{-k},\qquad k\ge0.$$
Then, for every $0<r<\rho$ and $h\in\N$,
\begin{equation}\label{eq:bernstein-series}
\sum_{k\ge0}\|H_k\|_{C^h(\overline B_r)}\le C_{d,r,\rho,\beta,h}M.
\end{equation}
Consequently, $\sum_{k\ge0}H_k$ converges in $C^\infty_{\mathrm{loc}}(B_\rho)$.
\end{proposition}
\begin{proof}
Fix $0<r<\rho$ and $h\in\N$. By homogeneity and the assumed bound, we have
$$\|H_k\|_{L^\infty(\overline B_\rho)}=\rho^k\|H_k\|_{L^\infty(\mathbb S^{d-1})}\le M(1+k)^\beta.$$
Applying \eqref{eq:bernstein-two-radii} with $s=\rho$, we obtain for $|\nu|\le h$ and $k\ge|\nu|$,
$$\begin{aligned}
\|\partial^\nu H_k\|_{L^\infty(\overline B_r)}&\le C_{d,\nu}\rho^{-|\nu|}(1+k)^{|\nu|}\Big(\frac r\rho\Big)^{k-|\nu|}\|H_k\|_{L^\infty(\overline B_\rho)}\\
&\le C_{d,\nu}r^{-|\nu|}M(1+k)^{\beta+|\nu|}\Big(\frac r\rho\Big)^k.
\end{aligned}$$
For $k<|\nu|$, the derivative $\partial^\nu H_k$ vanishes. By \eqref{eq:C-h-norm}, taking the maximum over $|\nu|\le h$, we have
$$\|H_k\|_{C^h(\overline B_r)}\le C_{d,r,h}M(1+k)^{\beta+h}\Big(\frac r\rho\Big)^k.$$
Since $r/\rho<1$, summing over $k$ gives
$$\sum_{k\ge0}\|H_k\|_{C^h(\overline B_r)}\le C_{d,r,h}M\sum_{k\ge0}(1+k)^{\beta+h}\Big(\frac r\rho\Big)^k\le C_{d,r,\rho,\beta,h}M,$$
which proves \eqref{eq:bernstein-series}. Hence, the series
$\sum_{k\ge0}\partial^\nu H_k$ converges uniformly on $\overline B_r$ for every $0<r<\rho$ and every multi-index $\nu$. By termwise
differentiation, these limits are the corresponding derivatives of $\sum_{k\ge0}H_k$. Hence the series converges in
$C^\infty_{\mathrm{loc}}(B_\rho)$.
The proof is complete.
\end{proof}

Theorem~\ref{bases} can give  new  homogeneous expansions for partial-slice monogenic functions and monogenic functions with partial-slice structure.
\begin{theorem}[Taylor expansions in Kelvin polynomials]\label{thm:homogeneous-taylor}
Let $0<R\leq\infty$.
\begin{enumerate}
\item[\textup{(i)}] If $f\in\mathcal{SM}_{(p,q)}(B_R)$, then
$$f=\sum_{k=0}^\infty f_k,\qquad f_k=\sum_{\substack{|\mu|=k\\\mu\in\N^{p+1}}}P_\mu^{(p)}a_\mu\in\mathscr P_k^{p,q}.$$
\item[\textup{(ii)}] If $g\in\mathcal M_{(p,q)}(B_R)$, then
$$g=\sum_{k=0}^\infty g_k,\qquad g_k=\sum_{\substack{|\mu|=k\\\mu\in\N^{p+1}}}P_\mu^{(n-1)}b_\mu\in\mathscr A_k^{p,q}.$$
\end{enumerate}
Both expansions are unique and converge in $C^\infty_{\mathrm{loc}}(B_R)$.
\end{theorem}
\begin{proof}
\textup{(i)} Let $f\in\mathcal{SM}_{(p,q)}(B_R)$. By Theorem~\ref{Taylor}, we have
$$f=\sum_{k=0}^\infty f_k,\qquad f_k(\bx)=\sum_{\substack{|\mu|=k\\\mu\in\N^{p+1}}}\mathcal P_\mu(\bx)\frac{\partial_{\boldsymbol{x}_p}^\mu f(0)}{\mu!}\in\mathscr P_k^{p,q},$$
with locally uniform convergence on $B_R$. By Theorem~\ref{bases}, there exist unique coefficients $a_\mu\in\R_n$, $\mu\in\N^{p+1}$, such that
$$f_k=\sum_{|\mu|=k}P_\mu^{(p)}a_\mu.$$

\textup{(ii)} Let $g\in\mathcal M_{(p,q)}(B_R)$. Since $\mathcal{SM}_{(n-1,1)}(B_R)=\mathcal M(B_R)$, applying Theorem~\ref{Taylor} with  $(p,q)=(n-1,1)$ gives
$$g=\sum_{k=0}^\infty g_k,\qquad g_k(\bx)=\sum_{\substack{|\mu|=k\\\mu\in\N^n}}\mathcal P_\mu(\bx)\frac{\partial_{\boldsymbol{x}_{n-1}}^\mu g(0)}{\mu!}\in\mathcal M(\R^{n+1})\cap\R_n[\bx]_k,$$
with locally uniform convergence on $B_R$, where $\mathcal P_\mu$   are Fueter polynomials defined by Definition \ref{definition-Fueter} and should be understood with $(p,q)=(n-1,1)$.

Since $g\in\mathcal{S}_{(p,q)}(B_R)$, the representation formula in (\ref{Representation-partial-slice}) gives, for $\boldsymbol{x}_p+r\underline{\omega}\in B_R$,
$$g(t\boldsymbol{x}_p+tr\underline{\omega})=\frac{1-\underline{\omega}\underline{\eta}}2g(t\boldsymbol{x}_
p+tr\underline{\eta})+\frac{1+\underline{\omega}\underline{\eta}}2g(t\boldsymbol{x}_p-tr\underline{\eta})$$
for all sufficiently small $t>0$.  Hence
$$\begin{aligned}
g(t\boldsymbol{x}_p+tr\underline{\omega})=&\sum_{k=0}^\infty t^kg_k(\boldsymbol{x}_p+r\underline{\omega})\\
=&\frac{1-\underline{\omega}\underline{\eta}}{2}
\sum_{k=0}^\infty t^kg_k(\boldsymbol{x}_p+r\underline{\eta})+\frac{1+\underline{\omega}\underline{\eta}}{2}
\sum_{k=0}^\infty t^kg_k(\boldsymbol{x}_p-r\underline{\eta}).
\end{aligned}$$
Comparing coefficients of $t^k$, we obtain
$$ g_k(\boldsymbol{x}_p+r\underline{\omega})= \frac{1-\underline{\omega}\underline{\eta}}{2}g_k(\boldsymbol{x}_p+r\underline{\eta})
+\frac{1+\underline{\omega}\underline{\eta}}{2}g_k(\boldsymbol{x}_p-r\underline{\eta}).$$
By homogeneity, the representation formula for $g_k$ extends to $\R^{n+1}$. Hence $g_k\in\mathscr A_k^{p,q}$.  By Theorem~\ref{bases}, there exist unique coefficients $b_\mu\in\R_n$, $\mu\in\N^{p+1}$, such that
$$g_k=\sum_{|\mu|=k}P_\mu^{(n-1)}b_\mu.$$

To prove $C^\infty_{\mathrm{loc}}$ convergence in both cases, let $u_k=f_k$ or $u_k=g_k$. Fix $0<r<s<R$. Local uniform convergence gives $M_s:=\sup_k\|u_k\|_{L^\infty(\overline B_s)}<\infty$. By homogeneity, $\|u_k\|_{L^\infty(\mathbb S^n)}\le M_ss^{-k}$. Applying Proposition~\ref{prop:homogeneous-series} with $d=n+1$, $\rho=s$, $M=M_s$ and $\beta=0$, we obtain
$$\sum_{k\ge0}\|u_k\|_{C^h(\overline B_r)}\le C_{n+1,r,s,h}M_s,\qquad h\in\N,$$
which gives uniform convergence of both series and of all their
termwise derivatives on every closed ball $\overline B_r$ with $0<r<R$.
Thus both series converge in $C^\infty_{\mathrm{loc}}(B_R)$. Uniqueness follows from uniqueness of homogeneous Taylor coefficients and Theorem~\ref{bases}. The proof is complete.
\end{proof}

\section{The twisted Fueter and Fueter--Sce mappings on polynomials}
From now on, let $n=p+q$, $N=(q-1)/2$, and $U=\R^{n+1}\setminus\{0\}$. Set
$$c_{p,q}:=2^{q-1}\frac{\Gamma\big(\frac{q+1}{2}\big)\Gamma\big(\frac{n+1}{2}\big)}{\Gamma\big(\frac{p+2}{2}\big)}>0.$$
By Theorem~\ref{bases}, every $F\in\bigoplus_{k\ge0}\mathscr P_k^{p,q}$ has a unique finite expansion
$$F=\sum_{\mu\in\N^{p+1}}P_\mu^{(p)}a_\mu.$$
Define the twisted Fueter  mapping
\begin{equation}\label{Kelvin-Fueter-mapping-polynomials}
\FF:\bigoplus_{k\ge0}\mathscr P_k^{p,q}\longrightarrow\bigoplus_{k\ge0}\mathscr A_k^{p,q},\qquad
 \sum_{\mu\in\N^{p+1}}P_\mu^{(p)}a_\mu\mapsto c_{p,q}\sum_\mu P_\mu^{(n-1)}a_\mu.\end{equation}

Recall that the  Fueter--Sce mapping in Theorem \ref{thm:ampa-fueter-ck-gck}  is   $(-\Delta)^{N},$ where $q=2N+1$ is odd and $\Delta$ denotes  the Laplacian in $\mathbb{R}^{n+1}$.  When $(p,q)=(0,n)$ with odd $n$, it reduces into the classical  Fueter--Sce mapping $(-\Delta)^{\frac{n-1}{2}}$,
which maps   slice monogenic functions  induced by holomorphic  functions defined on  intrinsic domains into  axially monogenic  functions.

For odd $q=2N+1$,   the twisted Fueter  mapping in (\ref{Kelvin-Fueter-mapping-polynomials}) also admits a direct differential realization on $U$ by the  Fueter--Sce mapping  and two Kelvin transforms  as
\begin{equation}\label{eq:Kelvin-Fueter-punctured}
\FF F=\mathcal I_{n-1}(-\Delta)^N\mathcal I_pF\qquad\text{on }U,\quad N=\frac{q-1}{2} \in \mathbb{N}.
\end{equation}
 In fact, direct differentiation of the Cauchy kernel in (\ref{Cauchy-kernel}) gives
$$-\Delta K_\lambda=(\lambda+2)(n-1-\lambda)K_{\lambda+2},\qquad\text{on }U.$$
By iterating, we obtain
$$(-\Delta)^N K_p=\prod_{j=0}^{N-1}(p+2+2j)(n-1-p-2j)K_{p+2N}.$$
Since $q=2N+1$ and $n=p+q$, we have $p+2N=n-1$. Hence
$$(-\Delta)^N K_p=\prod_{j=0}^{N-1}(p+2+2j)(2N-2j)K_{n-1}
=4^N N!\Big(\frac{p+2}{2}\Big)_N K_{n-1}.$$
Consequently, using the commutativity of $\Delta$ with derivatives $\partial^\mu$, we obtain
\begin{equation}\label{Fueter-T}
(-\Delta)^N T_\mu^{(p)}=4^N N!\Big(\frac{p+2}{2}\Big)_N T_\mu^{(n-1)}=c_{p,q}T_\mu^{(n-1)},\qquad\text{on }U.\end{equation}
From Lemma \ref{kelvin}, we have $\mathcal I_p P_\mu^{(p)}=T_\mu^{(p)}$ on $U$, and then applying $\mathcal I_{n-1}$ yields
$$\mathcal I_{n-1} (-\Delta)^N \mathcal I_p P_\mu^{(p)}= c_{p,q} \mathcal I_{n-1} T_\mu^{(n-1)}= c_{p,q}P_\mu^{(n-1)},\qquad\text{on }U.$$
Hence the conclusion in (\ref{eq:Kelvin-Fueter-punctured}) follows directly from right-linearity.

For all possible $q$, we have
\begin{proposition}\label{main}
The map $\FF$ is a right $\R_n$-module isomorphism satisfying
$$\FF(\mathscr P_k^{p,q})=\mathscr A_k^{p,q},\qquad k\in\N.$$
\end{proposition}

\begin{proof}
By Theorem~\ref{bases}, the families
\[
\{P_\mu^{(p)}:|\mu|=k\},
\qquad
\{P_\mu^{(n-1)}:|\mu|=k\}
\]
are right $\R_n$-bases of $\mathscr P_k^{p,q}$ and $\mathscr A_k^{p,q}$, respectively. Since $c_{p,q}\ne0$, the map
\[
\FF^{-1}\left(\sum_\mu P_\mu^{(n-1)}a_\mu\right)
=c_{p,q}^{-1}\sum_\mu P_\mu^{(p)}a_\mu
\]
is well-defined and right $\R_n$-linear. Moreover,
\[
\FF^{-1}\FF=\mathrm{Id},\qquad
\FF\FF^{-1}=\mathrm{Id}.
\]
Since $P_\mu^{(p)}$ and $P_\mu^{(n-1)}$ are homogeneous of degree $|\mu|$, we obtain
\[
\FF(\mathscr P_k^{p,q})=\mathscr A_k^{p,q},
\qquad k\in\N,
\]
which completes the proof.
\end{proof}
Taking $(p,q)=(0,n)$  in Proposition~\ref{main} and using $P_k^{(0)}(x)=x^k$ for $k\in \mathbb{N}$, we obtain   the  result  in the   slice monogenic case.

\begin{corollary}\label{cor:p-zero}
For every $k\in\N$, we have
\[
\mathfrak{F}_{0,n}(x^k)=c_{0,n}P_k^{(n-1)}(x),
\qquad
c_{0,n}=2^{n-1}\Gamma^2\big(\frac{n+1}{2}\big).
\]
\end{corollary}

The following polynomial right inverse of $\Delta_p$ will be used to construct homogeneous polynomial preimages under the Fueter--Sce mapping.
\begin{lemma}\label{lem:polynomial-right-inverse}
Let $\Delta'=\sum_{j=1}^p\partial_{x_j}^2$ and define, for an $\R_n$-valued polynomial $a$ in the real variables $x_0,\ldots,x_p$,
$$(Ja)(x_0,x_1,\ldots,x_p)=\int_0^{x_0}(x_0-t)a(t,x_1,\ldots,x_p)\,dt,\qquad \mathcal Ra=J\sum_{j\ge0}(-\Delta'J)^ja.$$
Then the sum is finite  and $\mathcal R$ is right $\R_n$-linear.
Moreover, for every $k,m\in\N$, it holds that
\begin{equation}\label{right-inverse}
\mathcal R^m\bigl(\R_n[\boldsymbol{x}_p]_k\bigr)\subseteq\R_n[\boldsymbol{x}_p]_{k+2m},\qquad \Delta_p^m\mathcal R^m=\mathrm{Id}.
\end{equation}
\end{lemma}
\begin{proof}
Since $J$ integrates only in $x_0$, we have $\Delta'J=J\Delta'$ and $\partial_{x_0}^2J=\mathrm{Id}$. For each such polynomial $a$, choose $\ell\in\N$ such that $(\Delta')^{\ell+1}a=0$. Then
$$(-\Delta'J)^{\ell+1}a=(-1)^{\ell+1}J^{\ell+1}(\Delta')^{\ell+1}a=0,$$
so the sum defining $\mathcal Ra$ is finite. Moreover,
$$\begin{aligned}
\Delta_p\mathcal Ra
&=(\partial_{x_0}^2+\Delta')J\sum_{j=0}^{\ell}(-\Delta'J)^ja\\
&=\sum_{j=0}^{\ell}(-\Delta'J)^ja-\sum_{j=1}^{\ell+1}(-\Delta'J)^ja=a.
\end{aligned}$$
Consequently, for $m\ge1$,
$$\Delta_p^m\mathcal R^m=\Delta_p^{m-1}(\Delta_p\mathcal R)\mathcal R^{m-1}=\Delta_p^{m-1}\mathcal R^{m-1}=\cdots=\mathrm{Id}.$$
For $\alpha\in\N^{p+1}$, we have
$$J(\boldsymbol{x}_p^\alpha)=\frac{x_0^{\alpha_0+2}x_1^{\alpha_1}\cdots x_p^{\alpha_p}}{(\alpha_0+1)(\alpha_0+2)}.$$
Thus $J$ raises homogeneous degree by two, while $\Delta'J$ preserves homogeneous degree, proving the inclusion in \eqref{right-inverse}. Right $\R_n$-linearity follows from the definitions of $J$ and $\Delta'$.  The proof is complete.
\end{proof}
If $p=0$, then $\Delta'=0$ and $\mathcal R=J$, so repeated integration gives
\begin{equation}\label{R-m-zero}
 \mathcal R^m(x_0^k b)=\frac{k!}{(k+2m)!}x_0^{k+2m}b,\qquad b\in\R_n.\end{equation}

Combining Lemma~\ref{lem:polynomial-right-inverse} with the CK--GCK intertwining formula \eqref{ck-fueter}, we obtain all homogeneous polynomial preimages under the Fueter--Sce mapping.
\begin{theorem}\label{surjectivity}
Let $q=2N+1\geq 1$ be odd and $k\in\N$. Then the Fueter-Sce mapping
\[(-\Delta)^N:\mathscr P_{k+2N}^{p,q}\longrightarrow\mathscr A_k^{p,q}\]
is surjective. More precisely, for $M\in\mathscr A_k^{p,q}$, all its preimages of $(-\Delta)^N$ in $\mathscr P_{k+2N}^{p,q}$ are
\begin{equation}\label{H-full}
H=\frac1{\kappa_q}\CK\left[\mathcal R^N\left(M|_{\R^{p+1}}\right)\right]+\CK[h],\qquad
 h\in\R_n[\boldsymbol{x}_p]_{k+2N},\quad\Delta_p^Nh=0. \end{equation}
Here $\kappa_q$ is defined in \eqref{ck-fueter} of Theorem~\ref{thm:ampa-fueter-ck-gck}.
Moreover,
$$\dim_{\R}\ker\bigl((-\Delta)^N|_{\mathscr P_{k+2N}^{p,q}}\bigr)=2^n\Bigl(\binom{k+2N+p}{p}-\binom{k+p}{p}\Bigr).$$
\end{theorem}
\begin{proof}
By \eqref{ck-fueter} in Theorem~\ref{thm:ampa-fueter-ck-gck}, we have for every homogeneous polynomial $a\in\R_n[\boldsymbol{x}_p]_{k+2N}$,
$$(-\Delta)^N\CK[a]=\kappa_q\GCK[\Delta_p^Na].$$
Write $H=\CK[a]$. By the uniqueness of the generalized CK-extension in  Theorem \ref{generalized-CK-extension} and Lemma~\ref{lem:polynomial-right-inverse}, we have for $M\in\mathscr A_k^{p,q}$
\[\begin{aligned}
(-\Delta)^NH=M
&\iff \kappa_q\Delta_p^Na=M|_{\R^{p+1}}\\
&\iff \Delta_p^N\left(a-\kappa_q^{-1}\mathcal R^N(M|_{\R^{p+1}})\right)=0.
\end{aligned}\]
By Lemma~\ref{lem:polynomial-right-inverse}, $\mathcal R^N$ raises homogeneous degree by $2N$. This proves the description of all preimages  as in  \eqref{H-full}
and surjectivity. The kernel dimension follows from \eqref{dimensions} and the rank--nullity theorem. The proof is complete.
\end{proof}

 Taking $h=0$ and $M=P_\mu^{(n-1)}$ in \eqref{H-full} of Theorem~\ref{surjectivity} and using Proposition~\ref{main}, we obtain the following result.
\begin{corollary}\label{H-formular}
Let $q=2N+1\geq1$ be odd and $\mu\in\N^{p+1}$. Define
$$H_\mu=\frac1{\kappa_q}\CK\left[\mathcal R^N\left(P_\mu^{(n-1)}|_{\R^{p+1}}\right)\right]\in\mathscr P_{|\mu|+2N}^{p,q}.$$
Then
$$(-\Delta)^NH_\mu=P_\mu^{(n-1)}=c_{p,q}^{-1}\FF P_\mu^{(p)}.$$
\end{corollary}

In the slice monogenic case $(p,q)=(0,n)$ with odd $n=2N+1$, Corollary~\ref{H-formular} yields an explicit preimage of $P_k^{(n-1)}$. Indeed, by \eqref{pzero-gck} in Corollary~\ref{recovery}, we have
$$P_k^{(n-1)}(x_0)=\frac{(n)_k}{k!}x_0^k.$$
Hence, by \eqref{R-m-zero} and Corollary~\ref{H-formular}, we have
$$H_k=\frac{1}{\kappa_n}\CK\left[\mathcal R^N\left(P_k^{(n-1)}|_{\R}\right)\right]=\frac{(n)_k}{\kappa_n(k+n-1)!}x^{k+n-1}=c_{0,n}^{-1}x^{k+n-1},$$
where $\kappa_n(n-1)!=c_{0,n}$.

On the other hand, since $K_0(x)=x^{-1}$ and $\partial_{x_0}^kx^{-1}=(-1)^kk!x^{-k-1}$, we have $T_k^{(0)}(x)=x^{-k-1}$. Thus, by \eqref{qian} and \eqref{Fueter-T} with $(p,q)=(0,n)$, we obtain
$$P^{(-k-1)}(x)=(-\Delta)^{\frac{n-1}{2}}T_k^{(0)}(x)=c_{0,n}T_k^{(n-1)}(x),\qquad x\ne0.$$
Applying the Kelvin inversion $\mathcal I_{n-1}$ to both sides yields
$$P^{(k)}=c_{0,n}P_k^{(n-1)}.$$
Consequently,
$$(-\Delta)^{\frac{n-1}{2}}x^{k+n-1}=c_{0,n}P_k^{(n-1)}=P^{(k)},$$
where $P^{(k)}$ denotes the monomial defined in \eqref{qian}. The last identity recovers the corresponding result of Qian \cite[Theorem 1(iii)]{Qian-97}; see also \cite[Proposition 1(vii)]{Qian-01}.

Moreover, by Theorem~\ref{surjectivity}, $H_k=c_{0,n}^{-1}x^{k+n-1}$ is the unique preimage of $P_k^{(n-1)}$ in $\mathscr P_{k+n-1}^{0,n}$ under $(-\Delta)^{\frac{n-1}{2}}$.

We can give an exact homogeneous inverse norm of $\mathfrak{F}_{0,n}$ restricted to $\mathscr P_k^{0,n}$.
\begin{corollary}
Let $k\in\N$. Equip $\mathscr P_k^{0,n}$ and $\mathscr A_k^{0,n}$ with the supremum norm on $\mathbb S^n$. Then
\begin{equation}\label{eq:p0-exact-inverse}
\bigl\|(\mathfrak{F}_{0,n}|_{\mathscr P_k^{0,n}})^{-1}\bigr\|_{L^\infty(\mathbb S^n)\to L^\infty(\mathbb S^n)}=\frac{k!}{c_{0,n}(n)_k},\qquad c_{0,n}=2^{n-1}\Gamma^2\!\left(\frac{n+1}{2}\right).
\end{equation}
\end{corollary}
\begin{proof}
The coefficients in \eqref{eq:pzero-gegenbauer} are nonnegative and sum to $(n)_k/k!$.
Note that $|x^{k-j}\overline{x}^{\,j}|=|x|^k$ and then
\[
|P_k^{(n-1)}(x)|\le\frac{(n)_k}{k!}|x|^k,\qquad
P_k^{(n-1)}(1)=\frac{(n)_k}{k!}.
\]
Thus $\|P_k^{(n-1)}\|_{L^\infty(\mathbb S^n)}=(n)_k/k!$. Noticing  that $P_k^{(n-1)}(x)$ are paravectors,  we have by Proposition  \ref{paravectors} $$|P_k^{(n-1)}(x)b|=|P_k^{(n-1)}(x)||b|, \quad b\in\R_n.$$
 By Corollary \ref{cor:p-zero}, it holds that
$$\mathfrak{F}_{0,n}(x^kb)=c_{0,n}P_k^{(n-1)}b,\qquad \|x^kb\|_{L^\infty(\mathbb S^n)}=|b|,$$
which  proves \eqref{eq:p0-exact-inverse}.  The proof is complete.
\end{proof}

Recall  $B_R=\{x\in\R^{n+1}:|x|<R\}$ and    $\operatorname{Tr}f=f|_{r=0}$. Denote $B_R^p=B_R\cap\R^{p+1}$ and
\begin{equation}\label{GSM-trace}
\mathscr E_{p,q}(B_R)=\operatorname{Tr}\bigl(\mathcal{SM}_{(p,q)}(B_R)\bigr),\end{equation}
and
\[\ker\bigl((-\Delta)^N|_{\mathcal{SM}_{(p,q)}(B_R)}\bigr)
=\left\{f\in\mathcal{SM}_{(p,q)}(B_R):(-\Delta)^Nf=0\text{ on }B_R\right\}.\]
\begin{corollary} \label{thm:ordinary-fueter-kernel}
Let  $0<R\le\infty$ and $q=2N+1\ge3$ be odd. Then
$$\ker\bigl((-\Delta)^N|_{\mathcal{SM}_{(p,q)}(B_R)}\bigr)=\bigl\{\CK[a]:a\in\mathscr E_{p,q}(B_R),\ \Delta_p^Na=0\text{ on }B_R^p\bigr\}.$$
This kernel is finite dimensional if and only if $p=0$; in that case the kernel consists of the polynomials
$\sum_{j=0}^{2N-1}x^j a_j$ with $a_j\in\mathbb R_n$.
\end{corollary}
\begin{proof}
For $f=\CK[f_0]\in \mathcal{SM}_{(p,q)}(B_R)$ as in Theorem~\ref{slice-Cauchy-Kovalevsky-extension}, Theorem~\ref{thm:ampa-fueter-ck-gck} gives
\[(-\Delta)^Nf=\kappa_q \GCK[\Delta_p^N f_0]\]
on $B_R$. Hence, from the uniqueness of the generalized CK-extension in  Theorem \ref{generalized-CK-extension}, we have
\[(-\Delta)^Nf=0\text{ on }B_R\iff\Delta_p^N f_0=0\text{ on }B_R^p.\]
For $p=0$ and $N\ge1$, $\partial_{x_0}^{2N} f_0=0$ yields $f_0(x_0)=\sum_{j=0}^{2N-1}x_0^ja_j, a_j\in \mathbb{R}_n$  and then $f(x)=\sum_{j=0}^{2N-1}x^ja_j$. For $p\ge1$, the harmonic polynomials $\operatorname{Re}(x_0+\mathrm i x_1)^k$ ($k\in\N$) give linearly independent CK-extensions in the kernel $\ker\bigl((-\Delta)^N|_{\mathcal{SM}_{(p,q)}(B_R)}\bigr)$. The proof is complete.
\end{proof}

\section{Twisted Fueter mappings and topological isomorphisms for functions}
Throughout this section, let $p\in\N$, $q\in\N\setminus\{0\}$, and $n=p+q$.
By Theorem~\ref{thm:homogeneous-taylor}(i), every $f\in\mathcal{SM}_{(p,q)}(B_R)$ admits a homogeneous Taylor expansion. We use these expansions to extend the twisted Fueter mapping from polynomials to all functions in $\mathcal{SM}_{(p,q)}(B_R)$.
We use the $C^h$ norms defined in \eqref{eq:C-h-norm}.
For $m\in\N$, let $\mathbb S^m$ denote the unit sphere in $\mathbb R^{m+1}$ and let $d\sigma_m$ be its standard surface measure, with counting measure when $m=0$.  We write $d\sigma$ when the sphere is clear from the context, and
$$|\mathbb S^m|=\int_{\mathbb S^m}d\sigma_m=\frac{2\pi^{(m+1)/2}}{\Gamma((m+1)/2)}.$$
For $\R_n$-valued functions, we use the real $L^2$ inner product and norm
$$\langle f,g\rangle_{L^2(\mathbb S^m)}=\int_{\mathbb S^m}\langle f(x),g(x)\rangle\,d\sigma_m(x),\qquad \|f\|_{L^2(\mathbb S^m)}^2=\int_{\mathbb S^m}|f(x)|^2\,d\sigma_m(x).$$
Orthogonality is understood with respect to this real inner product. In particular, the orthogonality of scalar spherical harmonics of distinct degrees applies componentwise to $\R_n$-valued spherical harmonics.

\subsection{Technical Lemmas: two estimates}

We first establish polynomial growth estimates for CK-extension and GCK-extension and for the twisted Fueter mapping, which will ensure convergence of the homogeneous series and their derivatives on compact subsets of balls.

In the following proof, we use the Jacobi polynomials and their properties recalled in Appendix~\ref{app:jacobi}.

\begin{lemma}\label{lem:CK-poly}
For each $p\ge0$ and $q\ge1$, there is $C_{p,q}>0$ such that for all $k\in\N$ and $a\in \mathbb R_n[\boldsymbol{x}_p]_k$
\begin{enumerate}
\item[\textup{(i)}]
\begin{equation}\label{eq:CK-extension-growth}
\|\CK[a]\|_{L^\infty(\mathbb S^n)}\le C_{p,q}(1+k)^{n/2+1}\|a\|_{L^2(\mathbb S^p)};
\end{equation}
\item[\textup{(ii)}]
$$\|\GCK[a]\|_{L^\infty(\mathbb S^n)}\le C_{p,q}(1+k)^{n/2+1}\|a\|_{L^2(\mathbb S^p)}.$$
\end{enumerate}
\end{lemma}
\begin{proof}
Write $d\sigma$ for the standard surface measure on each sphere below, and $|\mathbb S|=2\pi^{q/2}/\Gamma(q/2)$ for the surface area of $\mathbb S$. When $(p,q)=(n-1,1)$, we have $\mathbb S=\{-e_n,e_n\}$, and the measure on $\mathbb S$ is the counting measure, so that $|\mathbb S|=2$.
\textup{(i)}
For $(p,q)=(0,n)$, write $a(x_0)=x_0^k b$ with $b\in\R_n$. Then $\CK[a](x)=x^k b$. Since $\mathbb S^0=\{-1,1\}$ carries counting measure, Proposition~\ref{paravectors} gives
$$\|a\|_{L^2(\mathbb S^0)}^2=|a(1)|^2+|a(-1)|^2=2|b|^2,\qquad \|\CK[a]\|_{L^\infty(\mathbb S^n)}=|b|.$$
Thus
$$\|\CK[a]\|_{L^\infty(\mathbb S^n)}=\frac1{\sqrt2}\|a\|_{L^2(\mathbb S^0)},$$
which proves \eqref{eq:CK-extension-growth} for $p=0$.

For the remainder of the proof of (i), assume that $p\ge1$.
Write $x=\boldsymbol{x}_p+r\underline{\omega}$ and $\CK[a](x)=A(\boldsymbol{x}_p,r)+\underline{\omega}B(\boldsymbol{x}_p,r)$ for $a\in\R_n[\boldsymbol{x}_p]_k$.
By the even part of the CK expansion \eqref{ck}, we have
$$A(\boldsymbol{x}_p,r)=\sum_{\ell=0}^{\lfloor k/2\rfloor}\frac{(-1)^\ell r^{2\ell}}{(2\ell)!}\Delta_p^\ell a(\boldsymbol{x}_p).$$
By the harmonic Fischer decomposition (cf. \cite[Theorem 1.1.3]{Dai-Xu}), we have
$$a(\boldsymbol{x}_p)=\sum_{j=0}^{\lfloor k/2\rfloor}|\boldsymbol{x}_p|^{2j}h_{k-2j}(\boldsymbol{x}_p),\qquad \Delta_p h_{k-2j}=0,$$
where $h_{k-2j}$ is homogeneous of degree $k-2j$.

For each $j$, put $m=k-2j$ and $\beta=m+(p-1)/2$. Since $h_m$ is homogeneous of degree $m$ and $\Delta_p h_m=0$, Euler's identity gives
$$\Delta_p\bigl(|\boldsymbol{x}_p|^{2j}h_m\bigr)=4j(j+\beta)|\boldsymbol{x}_p|^{2j-2}h_m,\qquad j\ge1.$$
Iterating, we obtain
$$\Delta_p^\ell\bigl(|\boldsymbol{x}_p|^{2j}h_m\bigr)
=4^\ell\frac{j!}{(j-\ell)!}\frac{\Gamma(j+\beta+1)}{\Gamma(j+\beta-\ell+1)}
|\boldsymbol{x}_p|^{2(j-\ell)}h_m,\qquad 0\le\ell\le j.$$

On $\mathbb S^n\subset\R^{n+1}$, write
$$s=r^2,\qquad \boldsymbol{x}_p=\sqrt{1-s}\,\theta,\qquad \theta\in\mathbb S^p.$$
Then
$$\begin{aligned}
A(\boldsymbol{x}_p,r)
=\sum_{j=0}^{\lfloor k/2\rfloor}(1-s)^{m/2}h_m(\theta)
\sum_{\ell=0}^j
\frac{(-4)^\ell j!\,\Gamma(j+\beta+1)}
{(2\ell)!(j-\ell)!\,\Gamma(j+\beta-\ell+1)}
s^\ell(1-s)^{j-\ell}.
\end{aligned}$$
Note that, by \eqref{eq:jacobi-endpoint} and \eqref{eq:jacobi-binomial} with $\alpha=-1/2$,
$$\sum_{\ell=0}^j
\frac{(-4)^\ell j!\,\Gamma(j+\beta+1)}{(2\ell)!(j-\ell)!\,\Gamma(j+\beta-\ell+1)}
s^\ell(1-s)^{j-\ell}=\frac{P_j^{(-1/2,\beta)}(1-2s)}{P_j^{(-1/2,\beta)}(1)}.$$
Consequently,
$$A(\boldsymbol{x}_p,r)=\sum_{j=0}^{\lfloor k/2\rfloor}(1-s)^{m/2}h_m(\theta)
\frac{P_j^{(-1/2,\beta)}(1-2s)}{P_j^{(-1/2,\beta)}(1)}.$$

The surface measure on $\mathbb S^n\subset\R^{n+1}$, in the coordinates $x=\sqrt{1-s}\,\theta+\sqrt{s}\,\underline{\omega}$, is
$$d\sigma(x)=\frac12s^{q/2-1}(1-s)^{(p-1)/2}\,ds\,d\sigma(\theta)\,d\sigma(\underline{\omega}).$$
The spherical harmonics $h_{k-2j}$ of distinct degrees are mutually orthogonal (cf. \cite[Theorem 1.1.2]{Dai-Xu}). Consequently,
\begin{equation}\label{eq:CK-A-L2-J}
\begin{aligned}
\|A\|_{L^2(\mathbb S^n)}^2
&=\frac{|\mathbb S|}{2}
\sum_{j=0}^{\lfloor k/2\rfloor}
\|h_m\|_{L^2(\mathbb S^p)}^2
\int_0^1 s^{q/2-1}(1-s)^\beta
\left|\frac{P_j^{(-1/2,\beta)}(1-2s)}
{P_j^{(-1/2,\beta)}(1)}\right|^2ds\\
&\le\frac{|\mathbb S|}{2}
\sum_{j=0}^{\lfloor k/2\rfloor}
J_{j,\beta}\|h_m\|_{L^2(\mathbb S^p)}^2,
\end{aligned}
\end{equation}
where $m=k-2j$, $\beta=m+(p-1)/2$, and
$$J_{j,\beta}:=\int_0^1s^{-1/2}(1-s)^\beta
\left|\frac{P_j^{(-1/2,\beta)}(1-2s)}
{P_j^{(-1/2,\beta)}(1)}\right|^2ds.$$

We estimate $J_{j,\beta}$.
For $j=0$, we have
$$J_{0,\beta}=B\left(\frac12,\beta+1\right)\le\pi.$$
For $j\ge1$, the identities \eqref{eq:jacobi-endpoint} and \eqref{eq:jacobi-orthogonality} give
$$J_{j,\beta}
=\frac{\pi\,\Gamma(j+\beta+1)\Gamma(j+1)}
{(2j+\beta+1/2)\Gamma(j+\beta+1/2)\Gamma(j+1/2)}.$$
Put $u=j+\beta+1/2\ge j$ and $v=j+1/2\le3j/2$. Using the elementary inequality
$$\frac{\Gamma(t+1/2)}{\Gamma(t)}\le\sqrt t,\qquad t>0,$$
we obtain
$$J_{j,\beta}\le\pi\frac{\sqrt{uv}}{u+j}
\le\frac{\pi}{2}\sqrt{\frac32}<\pi.$$
Thus,
\begin{equation}\label{eq:CK-J-bound}
J_{j,\beta}\le\pi,\qquad j\in\N,\quad\beta\ge-\frac12.
\end{equation}
By the orthogonality of the Fischer components, we have
\begin{equation}\label{eq:CK-Fischer-L2}
\|a\|_{L^2(\mathbb S^p)}^2
=\sum_{j=0}^{\lfloor k/2\rfloor}\|h_m\|_{L^2(\mathbb S^p)}^2.
\end{equation}
Combining \eqref{eq:CK-A-L2-J}, \eqref{eq:CK-J-bound}, and \eqref{eq:CK-Fischer-L2}, we obtain
$$\begin{aligned}
\|A\|_{L^2(\mathbb S^n)}^2
&\le\frac{|\mathbb S|}{2}
\sum_{j=0}^{\lfloor k/2\rfloor}J_{j,\beta}\|h_m\|_{L^2(\mathbb S^p)}^2\\
&\le\frac{\pi|\mathbb S|}{2}
\sum_{j=0}^{\lfloor k/2\rfloor}\|h_m\|_{L^2(\mathbb S^p)}^2\\
&=\frac{\pi|\mathbb S|}{2}\|a\|_{L^2(\mathbb S^p)}^2.
\end{aligned}$$
Consequently, we have
$$\|A\|_{L^2(\mathbb S^n)}\le C_{p,q}\|a\|_{L^2(\mathbb S^p)},$$
where $C_{p,q}>0$ depends only on $p$ and $q$.

Since $A$ extends to a homogeneous polynomial of degree $k$ on $\R^{n+1}$, the Nikolskii inequality \cite[Theorem~5.5.1]{Dai-Xu} gives
\begin{equation}\label{A-bound}
\|A\|_{L^\infty(\mathbb S^n)}\le C_n(1+k)^{n/2}\|A\|_{L^2(\mathbb S^n)}\le C_{p,q}(1+k)^{n/2}\|a\|_{L^2(\mathbb S^p)}.\end{equation}

By \eqref{eq:bernstein-first-order-ball} and the homogeneity of $A$, we have
$$\begin{aligned}
\|D_{\boldsymbol{x}_p}A\|_{L^\infty(B_1)}
&\le C_n(1+k)\|A\|_{L^\infty(B_1)}\\
&=C_n(1+k)\|A\|_{L^\infty(\mathbb S^n)}.
\end{aligned}$$
By the CK-extension in \eqref{ck}, we have
$$\partial_rB=D_{\boldsymbol{x}_p}A,\qquad B(\boldsymbol{x}_p,0)=0,$$
and then
$$B(\boldsymbol{x}_p,r)=\int_0^rD_{\boldsymbol{x}_p}A(\boldsymbol{x}_p,t)\,dt,$$
where $|\boldsymbol{x}_p|^2+t^2\le1$ whenever $0\le t\le r$ and $|\boldsymbol{x}_p|^2+r^2\le1$. Hence,
\begin{equation}\label{B-bound}
\|B\|_{L^\infty(\mathbb S^n)}\le C_n(1+k)\|A\|_{L^\infty(\mathbb S^n)}.
\end{equation}
Therefore, \eqref{A-bound} and \eqref{B-bound} give
$$\begin{aligned}
\|\CK[a]\|_{L^\infty(\mathbb S^n)}
&\le\|A\|_{L^\infty(\mathbb S^n)}+\|B\|_{L^\infty(\mathbb S^n)}\\
&\le C_{p,q}(1+k)^{n/2+1}\|a\|_{L^2(\mathbb S^p)},
\end{aligned}$$
which proves (i).

\textup{(ii)}
By \cite[Theorem~5.4]{Xu-Sabadini-2}, for $x=\boldsymbol{x}_p+\underline{\boldsymbol{x}}_q$, we have
$$\GCK[a](x)=\frac1{|\mathbb S|}\int_{\mathbb S}\CK[a]\bigl(\boldsymbol{x}_p+\langle\underline{\boldsymbol{x}}_q,\underline\eta\rangle\underline\eta\bigr)\,d\sigma(\underline\eta).$$
This identity includes $q=1$, in which case $\mathbb S=\mathbb S^0$ and the integral is the sum over its two points. For every $x\in\mathbb S^n$ and $\underline\eta\in\mathbb S$, the Cauchy--Schwarz inequality gives
$$|\boldsymbol{x}_p|^2+|\langle\underline{\boldsymbol{x}}_q,\underline\eta\rangle|^2\le |\boldsymbol{x}_p|^2+|\underline{\boldsymbol{x}}_q|^2=1.$$
Consequently,
$$\begin{aligned}
|\GCK[a](x)|&\le\frac1{|\mathbb S|}\int_{\mathbb S}\big|\CK[a]\bigl(\boldsymbol{x}_p+\langle\underline{\boldsymbol{x}}_q,\underline\eta\rangle\underline\eta\bigr)\big|\,d\sigma(\underline\eta)\\
&\le\|\CK[a]\|_{L^\infty(\overline B_1)}.
\end{aligned}$$
Since $\CK[a]$ is a homogeneous polynomial of degree $k$, we have
$$\|\CK[a]\|_{L^\infty(\overline B_1)}=\|\CK[a]\|_{L^\infty(\mathbb S^n)}.$$
It follows from \eqref{eq:CK-extension-growth} that
$$\|\GCK[a]\|_{L^\infty(\mathbb S^n)}\le\|\CK[a]\|_{L^\infty(\mathbb S^n)}\le C_{p,q}(1+k)^{n/2+1}\|a\|_{L^2(\mathbb S^p)}.$$
The proof is complete.
\end{proof}
We need an auxiliary identity to  formulate the next two-sided estimates for the twisted Fueter mapping.
\begin{lemma}\label{lem:parameter-fischer}
For $k\in\N$, $\alpha\in\mathbb R$ and $\boldsymbol{x}_p\in\R^{p+1}$, let $Q_{\alpha,k}(\boldsymbol{x}_p,\boldsymbol t)$ be the homogeneous part of degree $k$ in $\boldsymbol t$ of the Taylor expansion at $\boldsymbol t=0$ of
$$Q_\alpha(\boldsymbol{x}_p,\boldsymbol t)=(\overline{\boldsymbol{x}}_p-|\boldsymbol{x}_p|^2\overline{\boldsymbol t})\big(1-2\langle\boldsymbol{x}_p,\boldsymbol t\rangle+|\boldsymbol{x}_p|^2|\boldsymbol t|^2\big)^{-\alpha}.$$
For each fixed $\boldsymbol t\in\R^{p+1}$, write the harmonic Fischer decomposition of $Q_{\alpha,k}(\boldsymbol{x}_p,\boldsymbol t)$ with respect to $\boldsymbol{x}_p$ as
$$Q_{\alpha,k}(\boldsymbol{x}_p,\boldsymbol t)=
\sum_{j=0}^{\lfloor(k+1)/2\rfloor}|\boldsymbol{x}_p|^{2j}H_{\alpha,k,j}(\boldsymbol{x}_p,\boldsymbol t),$$
where $H_{\alpha,k,j}(\boldsymbol{x}_p,\boldsymbol t)$ is a harmonic homogeneous polynomial of degree $k+1-2j$ in $\boldsymbol{x}_p$.
Then there exist polynomials $U_{k,j}(\boldsymbol{x}_p,\boldsymbol t)$, independent of $\alpha$, such that
\begin{equation}\label{eq:direct-fischer-multiplier}
H_{\alpha,k,j}(\boldsymbol{x}_p,\boldsymbol t)
=(\alpha)_{k-j}\Big(\alpha-\frac{p+1}{2}\Big)_jU_{k,j}(\boldsymbol{x}_p,\boldsymbol t),
\end{equation}
for all $\alpha\in\mathbb R$, $\boldsymbol{x}_p,\boldsymbol t\in\R^{p+1}$ and $0\le j\le\lfloor(k+1)/2\rfloor$.
\end{lemma}
Since the proof of Lemma~\ref{lem:parameter-fischer} is self-contained, we give
it in Appendix~\ref{app:parameter-fischer}.

By Lemma \ref{lem:parameter-fischer},  we  can formulate the following two-sided estimates for the twisted Fueter mapping.

\begin{lemma}\label{lem:spectrum}
Let $k\in\N$ and $a\in\R_n[\boldsymbol{x}_p]_k$. Put $f=\CK[a]$ and $b=(\FF f)|_{r=0}$. Then
\begin{enumerate}
\item[\textup{(i)}]
\begin{equation}\label{eq:initial-trace-spectral}
\|a\|_{L^2(\mathbb S^p)}\le C_{p,q}(1+k)^{-(q-1)/2}\|b\|_{L^2(\mathbb S^p)}.
\end{equation}
\item[\textup{(ii)}]
\begin{equation}\label{eq:initial-trace-spectral-forward}
\|b\|_{L^2(\mathbb S^p)}\le C_{p,q}(1+k)^{q-1}\|a\|_{L^2(\mathbb S^p)}.
\end{equation}
\item[\textup{(iii)}] For every $f_k\in\mathscr P_k^{p,q}$,
\begin{equation}\label{eq:Kelvin-homogeneous-forward}
\|\FF f_k\|_{L^\infty(\mathbb S^n)}\le C_{p,q}(1+k)^{n/2+q}\|f_k\|_{L^\infty(\mathbb S^n)}.
\end{equation}
\end{enumerate}
\end{lemma}

\begin{proof}
\medskip
\noindent\textbf{\textup{Step 1.}} \textup{Compare the harmonic Fischer components of the two traces.}\par

By Theorem~\ref{bases} and uniqueness of CK-extension, write
$$f=\sum_{|\mu|=k}P_\mu^{(p)}a_\mu,\qquad a=\sum_{|\mu|=k}P_\mu^{(p)}|_{r=0}\,a_\mu,\qquad b=c_{p,q}\sum_{|\mu|=k}P_\mu^{(n-1)}|_{r=0}\,a_\mu.$$
To compare the harmonic Fischer decompositions of $\overline{\boldsymbol{x}}_p a(\overline{\boldsymbol{x}}_p)$ and $\overline{\boldsymbol{x}}_p b(\overline{\boldsymbol{x}}_p)$, we use the generating identity \eqref{generating}. For $\alpha\in\{(p+2)/2,(n+1)/2\}$, we set $x=\overline{\boldsymbol{x}}_p$ and $\lambda=2\alpha-2$ in \eqref{generating}, multiply both sides on the left by $\overline{\boldsymbol{x}}_p$, and take the homogeneous part of degree $k$ in $\boldsymbol t$. Let $Q_{\alpha,k}$ be as defined in Lemma~\ref{lem:parameter-fischer}. Then we have
$$Q_{\alpha,k}=\sum_{|\mu|=k}\overline{\boldsymbol{x}}_pP_\mu^{(2\alpha-2)}(\overline{\boldsymbol{x}}_p)t^\mu.$$
Let $H_{\alpha,k,j}$ be the harmonic Fischer components of $Q_{\alpha,k}$ with respect to $\boldsymbol{x}_p$, as in Lemma~\ref{lem:parameter-fischer}.

Write the harmonic Fischer decomposition of $\overline{\boldsymbol{x}}_pa(\overline{\boldsymbol{x}}_p)$ with respect to $\boldsymbol{x}_p$ as
$$\overline{\boldsymbol{x}}_pa(\overline{\boldsymbol{x}}_p)=\sum_{j=0}^{\lfloor(k+1)/2\rfloor}|\boldsymbol{x}_p|^{2j}H_{k+1-2j}(\boldsymbol{x}_p),\qquad \Delta_pH_{k+1-2j}=0,$$
where $H_{k+1-2j}$ is homogeneous of degree $k+1-2j$. Since right multiplication by the constant coefficients $a_\mu$ preserves harmonicity and homogeneity in $\boldsymbol{x}_p$, uniqueness of the Fischer decomposition shows that $H_{k+1-2j}$ is obtained by multiplying each coefficient of $t^\mu$ in $H_{\frac{p+2}{2},k,j}$ on the right by $a_\mu$ and summing over $|\mu|=k$.

Since
$$\frac{p+2}{2}-\frac{p+1}{2}=\frac12,\qquad \frac{n+1}{2}-\frac{p+1}{2}=\frac q2,$$
applying \eqref{eq:direct-fischer-multiplier} with $\alpha=(p+2)/2$ and $\alpha=(n+1)/2$ yields
\begin{equation}\label{eq:spectrum-parameter-comparison}
H_{\frac{n+1}{2},k,j}=\frac{\big(\frac{n+1}{2}\big)_{k-j}}{\big(\frac{p+2}{2}\big)_{k-j}}\frac{(q/2)_j}{(1/2)_j}H_{\frac{p+2}{2},k,j}.
\end{equation}
Applying the same coefficient operation to both sides of \eqref{eq:spectrum-parameter-comparison} and using the expansion of $b$, we obtain
\begin{equation}\label{eq:spectrum-fischer-coeff}
\overline{\boldsymbol{x}}_pb(\overline{\boldsymbol{x}}_p)=\sum_{j=0}^{\lfloor(k+1)/2\rfloor}d_{k,j}^{p,q}|\boldsymbol{x}_p|^{2j}H_{k+1-2j},\qquad d_{k,j}^{p,q}=c_{p,q}\frac{\Big(\frac{n+1}{2}\Big)_{k-j}}{\Big(\frac{p+2}{2}\Big)_{k-j}}\frac{(q/2)_j}{(1/2)_j}.
\end{equation}

\medskip
\noindent\textbf{\textup{Step 2.}} \textup{Prove the two-sided $L^2$-estimates in (i) and (ii).}\par

For positive quantities $X$ and $Y$, we write $X\asymp_{p,q}Y$ if $C_{p,q}^{-1}Y\le X\le C_{p,q}Y$ for some constant $C_{p,q}\ge1$ depending only on $p$ and $q$. By the standard Gamma-ratio estimate, we have for fixed $\gamma,\delta>0$
$$\frac{\Gamma(m+\gamma)}{\Gamma(m+\delta)}\asymp_{\gamma,\delta}(1+m)^{\gamma-\delta},\qquad m\in\N.$$
Using $(\gamma)_m=\Gamma(m+\gamma)/\Gamma(\gamma)$, we apply this estimate to the two Pochhammer ratios in \eqref{eq:spectrum-fischer-coeff} and obtain
$$d_{k,j}^{p,q}\asymp_{p,q}(1+k-j)^{(q-1)/2}(1+j)^{(q-1)/2},\qquad 0\le j\le\lfloor(k+1)/2\rfloor.$$
Since
$$\frac{1+k}{2}\le1+k-j\le1+k,\qquad 1\le1+j\le1+k,$$
we obtain
\begin{equation}\label{eq:spectrum-coeff-bounds}
C_{p,q}^{-1}(1+k)^{(q-1)/2}\le d_{k,j}^{p,q}\le C_{p,q}(1+k)^{q-1}.
\end{equation}

Orthogonality of the harmonic Fischer components on $\mathbb S^p$, together with preservation of surface measure under Clifford conjugation and norm preservation under multiplication by the unit paravector $\overline{\boldsymbol{x}}_p$ (Proposition~\ref{paravectors}), gives
$$\begin{aligned}
\|a\|_{L^2(\mathbb S^p)}^2&=\sum_{j=0}^{\lfloor(k+1)/2\rfloor}\|H_{k+1-2j}\|_{L^2(\mathbb S^p)}^2,\\
\|b\|_{L^2(\mathbb S^p)}^2&=\sum_{j=0}^{\lfloor(k+1)/2\rfloor}(d_{k,j}^{p,q})^2\|H_{k+1-2j}\|_{L^2(\mathbb S^p)}^2.
\end{aligned}$$
For $(p,q)=(0,n)$, at most one Fischer component is nonzero, so the same identities hold on $\mathbb S^0$ with counting measure.

Hence, by orthogonality and the lower bound in \eqref{eq:spectrum-coeff-bounds}, we obtain
$$\|a\|_{L^2(\mathbb S^p)}\le C_{p,q}(1+k)^{-(q-1)/2}\|b\|_{L^2(\mathbb S^p)},$$
which proves (i). Similarly, the upper bound in \eqref{eq:spectrum-coeff-bounds} gives
$$\|b\|_{L^2(\mathbb S^p)}\le C_{p,q}(1+k)^{q-1}\|a\|_{L^2(\mathbb S^p)},$$
which proves (ii).

\medskip
\noindent\textbf{\textup{Step 3.}} \textup{Prove the estimate in (iii).}\par

Put $a_k=f_k|_{r=0}$ and $b_k=(\FF f_k)|_{r=0}$. By Proposition~\ref{main} and uniqueness of GCK-extension,  we have $\FF f_k=\GCK[b_k]$. Since $\mathbb S^p\subset\mathbb S^n$, it holds that
$$\|a_k\|_{L^2(\mathbb S^p)}\le|\mathbb S^p|^{1/2}\|f_k\|_{L^\infty(\mathbb S^n)}.$$
Hence, Lemma~\ref{lem:CK-poly}(ii) and \eqref{eq:initial-trace-spectral-forward} give
$$\begin{aligned}
\|\FF f_k\|_{L^\infty(\mathbb S^n)}&\le C_{p,q}(1+k)^{n/2+1}\|b_k\|_{L^2(\mathbb S^p)}\\
&\le C_{p,q}(1+k)^{n/2+q}\|a_k\|_{L^2(\mathbb S^p)}\\
&\le C_{p,q}(1+k)^{n/2+q}\|f_k\|_{L^\infty(\mathbb S^n)}.
\end{aligned}$$
This proves (iii) and completes the proof.
\end{proof}

\subsection{Topological isomorphisms for functions on balls}
Now we can extend  the twisted Fueter mapping from partial-slice monogenic polynomials to functions defined on arbitrary balls.
\begin{proposition}\label{ball-odd}
Let $0<R\le\infty$. For $f\in\mathcal{SM}_{(p,q)}(B_R)$ with the homogeneous Taylor expansion
$$f=\sum_{k=0}^\infty f_k,\qquad f_k=\sum_{\substack{\mu\in\N^{p+1}\\|\mu|=k}}P_\mu^{(p)}a_\mu,$$
define
\begin{equation}\label{ball-series}
\FF f:=\sum_{k=0}^\infty\FF f_k=c_{p,q}\sum_{k=0}^\infty\sum_{|\mu|=k}P_\mu^{(n-1)}a_\mu.
\end{equation}
Then the series converges in $C^\infty_{\mathrm{loc}}(B_R)$ and $\FF f\in\mathcal M_{(p,q)}(B_R)$. If $q=2N+1$ is odd, then
$$\FF f=\mathcal I_{n-1}(-\Delta)^N\mathcal I_pf\qquad\text{on }B_R\setminus\{0\}.$$
\end{proposition}
\begin{proof}
Let $f=\sum_{k=0}^\infty f_k$ be its homogeneous Taylor expansion, where $f_k\in\mathscr P_k^{p,q}$. Fix $0<\rho<R$ and $\underline\omega\in\mathbb S$. On the slice $\mathbb R^{p+1}+\mathbb R\underline\omega$, the homogeneous summands are harmonic of different degrees and hence orthogonal on its unit sphere $S_{\underline\omega}:=\mathbb S^n\cap(\mathbb R^{p+1}\oplus\underline\omega\mathbb R)$. By homogeneity and orthogonality, we have
$$\rho^{2k}\|f_k\|_{L^2(S_{\underline\omega})}^2\le\|f(\rho\,\cdot)\|_{L^2(S_{\underline\omega})}^2\le|\mathbb S^{p+1}|\|f\|_{L^\infty(\partial B_\rho)}^2.$$
Combining this estimate with the Nikolskii inequality \cite[Theorem~5.5.1]{Dai-Xu} gives
$$\|f_k\|_{L^\infty(\mathbb S^n\cap(\mathbb R^{p+1}\oplus\underline\omega\mathbb R))}\le C_{p}(1+k)^{(p+1)/2}\rho^{-k}\|f\|_{L^\infty(\partial B_\rho)}.$$
Since every point of $\mathbb S^n$ belongs to such a slice, the bound is uniform in $\underline\omega$, so
\begin{equation}\label{eq:input-homogeneous-bound}
\|f_k\|_{L^\infty(\mathbb S^n)}\le C_{p,q}(1+k)^{(p+1)/2}\rho^{-k}\|f\|_{L^\infty(\partial B_\rho)}.
\end{equation}
Hence, by \eqref{eq:Kelvin-homogeneous-forward},
$$\|\FF f_k\|_{L^\infty(\mathbb S^n)}\le C_{p,q}(1+k)^{n/2+q+(p+1)/2}\rho^{-k}\|f\|_{L^\infty(\partial B_\rho)}.$$

Applying Proposition~\ref{prop:homogeneous-series} to $H_k=\FF f_k$ with $d=n+1$, $M=C_{p,q}\|f\|_{L^\infty(\partial B_\rho)}$ and $\beta=n/2+q+(p+1)/2$, we obtain for every $0<r<\rho<R$ and $h\in\N$,
\begin{equation}\label{eq:forward-seminorm}
\sum_{k=0}^\infty\|\FF f_k\|_{C^h(\overline B_r)}\le C_{p,q,r,\rho,h}\|f\|_{L^\infty(\partial B_\rho)}.
\end{equation}
Hence the series in \eqref{ball-series} converges in $C^\infty_{\mathrm{loc}}(B_R)$.

By Proposition~\ref{main}, $\FF f_k\in\mathscr A_k^{p,q}$ for every $k$. By $C^\infty_{\mathrm{loc}}(B_R)$ convergence, we have
$$D(\FF f)=\sum_{k\ge0}D(\FF f_k)=0.$$
Since each $\FF f_k$ belongs to $\mathcal S_{(p,q)}(B_R)$, it satisfies \eqref{Representation-partial-slice}. By linearity, the formula holds for every partial sum. Passing to the limit, we obtain
$$\begin{aligned}
(\FF f)(\boldsymbol{x}_p+r\underline{\omega})
&=\frac{1-\underline{\omega}\underline{\eta}}{2}(\FF f)(\boldsymbol{x}_p+r\underline{\eta})\\
&\quad+\frac{1+\underline{\omega}\underline{\eta}}{2}(\FF f)(\boldsymbol{x}_p-r\underline{\eta}).
\end{aligned}$$
Hence $\FF f\in\mathcal M_{(p,q)}(B_R)$.

For $q=2N+1$, let $s_m=\sum_{k=0}^m f_k$. By \eqref{eq:Kelvin-Fueter-punctured}, we have
$$\sum_{k=0}^m\FF f_k=\mathcal I_{n-1}(-\Delta)^N\mathcal I_p s_m
\qquad\text{on }B_R\setminus\{0\}.$$
Since $\mathcal I_{n-1}(-\Delta)^N\mathcal I_p$ is a differential operator with smooth coefficients on $B_R\setminus\{0\}$, we may pass to the limit in $C^\infty_{\mathrm{loc}}(B_R\setminus\{0\})$ to obtain
$$\FF f=\mathcal I_{n-1}(-\Delta)^N\mathcal I_p f
\qquad\text{on }B_R\setminus\{0\}.$$ The proof is complete.
\end{proof}
In fact, for odd $q$, the smooth extension of $\mathcal I_{n-1}(-\Delta)^N\mathcal I_p f$ to $B_R$ is $\FF f$. Its value at the origin is $c_{p,q}f(0)$, as follows from the degree-zero term of the series defining $\FF f$.

Using the estimates in Lemmas~\ref{lem:CK-poly} and~\ref{lem:spectrum}, we establish a topological isomorphism of right Clifford modules between the spaces of partial-slice monogenic functions and monogenic functions with partial-slice structure on $B_R$. Both spaces are equipped with the compact-open $C^\infty$ topology, that is, the topology of uniform convergence of all derivatives on compact subsets of $B_R$.
\begin{theorem}[Topological isomorphisms on balls]\label{thm:same-ball}
Let $0<R\le\infty$. The  twisted Fueter mapping $\FF$ is a topological isomorphism of right $\R_n$-modules
$$\FF:\mathcal{SM}_{(p,q)}(B_R)\xrightarrow{\ \cong\ }\mathcal M_{(p,q)}(B_R).$$
\end{theorem}
\begin{proof}
\medskip
\noindent\textbf{\textup{Step 1.}} \textup{Construct polynomial preimages and estimate their norms.}\par

Let $g\in\mathcal M_{(p,q)}(B_R)$. By Theorem~\ref{thm:homogeneous-taylor}(ii), write
$$g=\sum_{k=0}^\infty g_k,\qquad g_k\in\mathscr A_k^{p,q},$$
with convergence in $C^\infty_{\mathrm{loc}}(B_R)$. For every $k\in\N$, Proposition~\ref{main} gives a unique polynomial
$$f_k:=\big(\FF|_{\mathscr P_k^{p,q}}\big)^{-1}g_k\in\mathscr P_k^{p,q}.$$

Put $a_k=f_k|_{r=0}$ and $b_k=g_k|_{r=0}$. By uniqueness of CK-extension, we have $f_k=\CK[a_k]$.

Applying \eqref{eq:CK-extension-growth} to $a_k$, followed by \eqref{eq:initial-trace-spectral} in Lemma \ref{lem:spectrum}, gives
\begin{equation}\label{eq:Kelvin-homogeneous-inverse}
\begin{aligned}
\|f_k\|_{L^\infty(\mathbb S^n)}
&\le C_{p,q}(1+k)^{n/2+1}\|a_k\|_{L^2(\mathbb S^p)}\\
&\le C_{p,q}(1+k)^{n/2+1-(q-1)/2}\|b_k\|_{L^2(\mathbb S^p)}\\
&\le C_{p,q}(1+k)^{(p+3)/2}\|g_k\|_{L^\infty(\mathbb S^n)},
\end{aligned}
\end{equation}
where the last inequality uses $n=p+q$ and
$$\|b_k\|_{L^2(\mathbb S^p)}\le|\mathbb S^p|^{1/2}\|g_k\|_{L^\infty(\mathbb S^n)}.$$

We next estimate $g_k$ in terms of $g$. Since each $g_k$ is a homogeneous monogenic polynomial of degree $k$, it is harmonic, and the restrictions $g_k|_{\mathbb S^n}$ are mutually orthogonal in $L^2(\mathbb S^n)$. For $0<\rho<R$, homogeneity and orthogonality therefore give
$$\begin{aligned}
\rho^{2k}\|g_k\|_{L^2(\mathbb S^n)}^2
&\le\sum_{j=0}^\infty\rho^{2j}\|g_j\|_{L^2(\mathbb S^n)}^2\\
&=\|g(\rho\,\cdot)\|_{L^2(\mathbb S^n)}^2\\
&\le|\mathbb S^n|\|g\|_{L^\infty(\partial B_\rho)}^2.
\end{aligned}$$
Combining this bound with the  Nikolskii inequality \cite[Theorem~5.5.1]{Dai-Xu}, we obtain
\begin{equation}\label{eq:harmonic-homogeneous-bound}
\begin{aligned}
\|g_k\|_{L^\infty(\mathbb S^n)}
&\le C_n(1+k)^{n/2}\|g_k\|_{L^2(\mathbb S^n)}\\
&\le C_n(1+k)^{n/2}\rho^{-k}\|g\|_{L^\infty(\partial B_\rho)}.
\end{aligned}
\end{equation}
Substituting \eqref{eq:harmonic-homogeneous-bound} into \eqref{eq:Kelvin-homogeneous-inverse} yields
\begin{equation}\label{eq:inverse-homogeneous-bound}
\|f_k\|_{L^\infty(\mathbb S^n)}\le C_{p,q}(1+k)^{(p+n+3)/2}\rho^{-k}\|g\|_{L^\infty(\partial B_\rho)\!}.
\end{equation}

\medskip
\noindent\textbf{\textup{Step 2.}} \textup{Prove surjectivity.}\par

Fix $0<\rho<R$. By \eqref{eq:inverse-homogeneous-bound}, we apply Proposition~\ref{prop:homogeneous-series} with $H_k=f_k$, $d=n+1$, $M=C_{p,q}\|g\|_{L^\infty(\partial B_\rho)}$ and $\beta=(p+n+3)/2$ to obtain, for every $0<r<\rho$ and $h\in\N$,
\begin{equation}\label{eq:Kelvin-inverse-series-convergence}
\sum_{k=0}^\infty\|f_k\|_{C^h(\overline B_r)}\le C_{p,q,r,\rho,h}\|g\|_{L^\infty(\partial B_\rho)}.
\end{equation}
It follows that $f:=\sum_{k=0}^\infty f_k$ converges in $C^\infty_{\mathrm{loc}}(B_R)$. Every partial sum belongs to $\mathcal{SM}_{(p,q)}(B_R)$, so Lemma~\ref{Weierstrass} gives $f\in\mathcal{SM}_{(p,q)}(B_R)$. Moreover, termwise differentiation at the origin shows that the $f_k$ are the homogeneous Taylor terms of $f$. Proposition~\ref{ball-odd} and \eqref{ball-series} therefore give
$$\FF f=\sum_{k=0}^\infty\FF f_k=\sum_{k=0}^\infty g_k=g.$$
Thus $\FF$ is surjective.

\medskip
\noindent\textbf{\textup{Step 3.}} \textup{Prove injectivity and right $\R_n$-linearity.}\par

Let $u\in\mathcal{SM}_{(p,q)}(B_R)$ satisfy $\FF u=0$. By Theorem~\ref{thm:homogeneous-taylor}(i), write
$$u=\sum_{k=0}^\infty u_k,\qquad u_k\in\mathscr P_k^{p,q},$$
with convergence in $C^\infty_{\mathrm{loc}}(B_R)$. By \eqref{ball-series}, it holds that
$$0=\FF u=\sum_{k=0}^\infty\FF u_k.$$
Each $\FF u_k$ is homogeneous of degree $k$, so uniqueness of homogeneous Taylor expansions gives $\FF u_k=0$ for every $k\in\N$. Proposition~\ref{main} implies $u_k=0$ for every $k$, and hence $u=0$. Thus $\FF$ is injective.

For $f,u\in\mathcal{SM}_{(p,q)}(B_R)$ and $c\in\R_n$, their homogeneous expansions and the polynomial right $\R_n$-linearity from Proposition~\ref{main} give
$$\FF(f+uc)=\sum_{k=0}^\infty\FF(f_k+u_kc)=\sum_{k=0}^\infty\big(\FF f_k+(\FF u_k)c\big)=\FF f+(\FF u)c.$$
Therefore $\FF$ is right $\R_n$-linear. Since $\FF$ is bijective, its inverse is also right $\R_n$-linear.

\medskip
\noindent\textbf{\textup{Step 4.}} \textup{Prove continuity of $\FF^{-1}$.}\par

Fix $0<r<\rho<R$ and $h\in\N$. For $g\in\mathcal M_{(p,q)}(B_R)$, Steps 1 and 2 give
$$\FF^{-1}g=\sum_{k=0}^\infty f_k,\qquad f_k=\big(\FF|_{\mathscr P_k^{p,q}}\big)^{-1}g_k.$$
By \eqref{eq:Kelvin-inverse-series-convergence}, we have
$$\|\FF^{-1}g\|_{C^h(\overline B_r)}\le\sum_{k=0}^\infty\|f_k\|_{C^h(\overline B_r)}\le C_{p,q,r,\rho,h}\|g\|_{L^\infty(\partial B_\rho)}.$$
Since $\partial B_\rho$ is a compact subset of $B_R$, this proves continuity of $\FF^{-1}$ for the compact-open $C^\infty$ topology.

\medskip
\noindent\textbf{\textup{Step 5.}} \textup{Prove continuity of $\FF$.}\par

By \eqref{eq:forward-seminorm}, for every $0<r<\rho<R$ and $h\in\N$, we have
$$\|\FF f\|_{C^h(\overline B_r)}\le \sum_{k=0}^\infty\|\FF f_k\|_{C^h(\overline B_r)}\le C_{p,q,r,\rho,h}\|f\|_{L^\infty(\partial B_\rho)}.$$
Since $\partial B_\rho$ is compact in $B_R$ and the seminorms $\|\cdot\|_{C^h(\overline B_r)}$ generate the compact-open $C^\infty$ topology, $\FF$ is continuous.
Thus $\FF$ is a topological isomorphism of right $\R_n$-modules.  The proof is complete.
\end{proof}
Denote by $\mathcal{AM}(B_R)=\mathcal M(B_R)\cap\mathcal S(B_R)$ the space of axially monogenic functions on $B_R$.
For $(p,q)=(0,n)$, Theorem~\ref{thm:same-ball} induces a topological isomorphism of
slice monogenic and axially monogenic functions on balls in every dimension. The following formulas make the isomorphism and its inverse explicit.
\begin{corollary}\label{cor:p0-same-ball}
Let $n\ge1$ and $0<R\le\infty$. The   twisted Fueter mapping $\mathfrak F_{0,n}$ is a topological isomorphism of right $\R_n$-modules
$$\mathfrak F_{0,n}:\mathcal{SM}(B_R)\xrightarrow{\ \cong\ }\mathcal{AM}(B_R).$$
For $f(x)=\sum_{k=0}^\infty x^ka_k\in\mathcal{SM}(B_R)$, we have
$$\mathfrak F_{0,n} f(x)=c_{0,n}\sum_{k=0}^\infty P_k^{(n-1)}(x)a_k,\qquad c_{0,n}=2^{n-1}\Gamma^2\bigl(\frac{n+1}{2}\bigr).$$
For $g\in\mathcal{AM}(B_R)$ with $g(t)=\sum_{k=0}^\infty t^kb_k$ on the real axis, the inverse is given by
$$\mathfrak F_{0,n}^{-1}g(x)=\frac1{c_{0,n}}\sum_{k=0}^\infty\frac{k!}{(n)_k}x^kb_k.$$
Both series converge in $C^\infty_{\mathrm{loc}}(B_R)$.
\end{corollary}
\begin{proof}
The assertions follow from Theorem~\ref{thm:same-ball}, Corollary~\ref{cor:p-zero}, and \eqref{pzero-gck}. The proof is complete.
\end{proof}

Recall the spaces $\mathscr E_{p,q}(B_R)$ and $\mathscr H_{p,q}(B_R)$ defined in \eqref{GSM-trace} and \eqref{GCK-trace}, respectively.
In analogy with Theorem~\ref{thm:ampa-fueter-ck-gck}, we establish the following intertwining identity for the twisted Fueter mapping $\FF$, CK-extension, and generalized CK-extension.

\begin{theorem}\label{thm:kelvin-ck-gck}
Let $0<R\le\infty$. Define
$$T_{p,q}:=\operatorname{Tr}\circ\FF\circ\CK:\mathscr E_{p,q}(B_R)\longrightarrow\mathscr H_{p,q}(B_R).$$
Then $T_{p,q}$ is an isomorphism of right $\R_n$-modules, and the following diagram commutes:
$$
\begin{array}{ccc}
\mathscr E_{p,q}(B_R)&\xrightarrow{\ \CK\ }&\mathcal{SM}_{(p,q)}(B_R)\\[6pt]
\big\downarrow\scriptstyle T_{p,q}&&\big\downarrow\scriptstyle\FF\\[6pt]
\mathscr H_{p,q}(B_R)&\xrightarrow{\ \GCK\ }&\mathcal M_{(p,q)}(B_R).
\end{array}
$$
If $q=2N+1$ is odd, then for $f_0\in\mathscr E_{p,q}(B_R)$ and $\boldsymbol{x}_p\in B_R^p\setminus\{0\}$,
\begin{equation}\label{eq:kelvin-restriction}
(T_{p,q}f_0)(\boldsymbol{x}_p)=\kappa_qK_{n-1}(\boldsymbol{x}_p)\left[\Delta_p^N\bigl(K_p(w)f_0(w^{-1})\bigr)\right]_{w=\boldsymbol{x}_p^{-1}},
\end{equation}
where $\kappa_q$ is as in \eqref{ck-fueter}.
\end{theorem}
\begin{proof}
Let $f=\CK[f_0]$ for $f_0\in\mathscr E_{p,q}(B_R)$. By Proposition~\ref{ball-odd}, $g:=\FF f$ belongs to $\mathcal M_{(p,q)}(B_R)$. By Theorem~\ref{generalized-CK-extension}, $\GCK$ is the inverse of restriction to $r=0$ in this class; hence $g=\GCK[\operatorname{Tr}g]=\GCK[T_{p,q}f_0]$, proving the commutative identity. By Theorems~\ref{slice-Cauchy-Kovalevsky-extension} and~\ref{generalized-CK-extension}, the restriction maps and their $\CK$/$\GCK$ inverses are bijections on the corresponding spaces; $\FF$ is a bijection by Theorem~\ref{thm:same-ball}. Hence $T_{p,q}$ is an isomorphism.

For odd $q=2N+1$, to derive \eqref{eq:kelvin-restriction}, fix $\boldsymbol{x}_p\in B_R^p\setminus\{0\}$ and put $w=\boldsymbol{x}_p^{-1}$. The Kelvin transform $F=\mathcal I_pf$ is partial-slice monogenic on a sufficiently small ball centered at $w$, contained in its exterior domain. This ball is a partially symmetric slice domain, so Theorem~\ref{thm:ampa-fueter-ck-gck} applies there. Moreover,
$$h(w)=\operatorname{Tr}F(w)=K_p(w)f_0(w^{-1}).$$
By Theorem~\ref{thm:ampa-fueter-ck-gck}, we have
$$\operatorname{Tr}((-\Delta)^NF)(w)=\kappa_q\Delta_p^Nh(w).$$
Applying $\mathcal I_{n-1}$ and restricting to $r=0$ gives \eqref{eq:kelvin-restriction}.
The proof is complete.
\end{proof}

We also obtain a continuous right inverse for the Fueter--Sce mapping for functions on the  ball.
\begin{theorem}\label{thm:ordinary-ball-surjective}
Let $q=2N+1$ be odd and $0<R\leq\infty$. Then the Fueter--Sce mapping
$$(-\Delta)^N:\mathcal{SM}_{(p,q)}(B_R)\longrightarrow\mathcal M_{(p,q)}(B_R)$$
is surjective and admits a continuous right $\R_n$-linear map $S$ satisfying $(-\Delta)^N S=\mathrm{Id}$, where both function spaces are equipped with the compact-open $C^\infty$ topology.
\end{theorem}
\begin{proof}
Let $g\in\mathcal M_{(p,q)}(B_R)$. By Theorem~\ref{thm:homogeneous-taylor}(ii), write $g=\sum_{k=0}^\infty g_k$, where $g_k\in\mathscr A_k^{p,q}$ and the series converges in $C^\infty_{\mathrm{loc}}(B_R)$. Put $b_k=g_k|_{r=0}$ and take the Fischer decomposition
$$b_k(\boldsymbol{x}_p)=\sum_{j=0}^{\lfloor k/2\rfloor}|\boldsymbol{x}_p|^{2j}H_{k-2j}(\boldsymbol{x}_p),\qquad \Delta_pH_{k-2j}=0,$$
where $H_{k-2j}$ is homogeneous of degree $k-2j$. For $(p,q)=(0,n)$, only the term $j=\lfloor k/2\rfloor$ can be nonzero, since the only degrees of nonzero homogeneous harmonic polynomials in one variable are $0$ and $1$.

For a homogeneous harmonic polynomial $H_m$ of degree $m$ and $\ell\ge1$, we have
$$\Delta_p\bigl(|\boldsymbol{x}_p|^{2\ell}H_m\bigr)=4\ell\Big(\ell+m+\frac{p-1}{2}\Big)|\boldsymbol{x}_p|^{2(\ell-1)}H_m.$$
Iterating this identity gives
\begin{equation}\label{eq:ordinary-radial-laplacian}
\Delta_p^N\bigl(|\boldsymbol{x}_p|^{2(j+N)}H_{k-2j}\bigr)=4^N(j+1)_N\Big(k-j+\frac{p+1}{2}\Big)_N|\boldsymbol{x}_p|^{2j}H_{k-2j}.
\end{equation}
Define
\begin{equation}\label{eq:ordinary-fischer-primitive}
a_{k+2N}(\boldsymbol{x}_p)=\frac1{\kappa_q4^N}\sum_{j=0}^{\lfloor k/2\rfloor}\frac{|\boldsymbol{x}_p|^{2(j+N)}H_{k-2j}(\boldsymbol{x}_p)}{(j+1)_N\bigl(k-j+\frac{p+1}{2}\bigr)_N},\qquad f_{k+2N}=\CK[a_{k+2N}].
\end{equation}
By \eqref{eq:ordinary-radial-laplacian}, we have $\Delta_p^N a_{k+2N}=\kappa_q^{-1}b_k$. Hence \eqref{ck-fueter} gives
\begin{equation}\label{eq-polynomial-inverse}
(-\Delta)^N f_{k+2N}=\kappa_q\GCK[\Delta_p^N a_{k+2N}]=\GCK[b_k]=g_k.
\end{equation}

For $0\le j\le k/2$, we have
$$(j+1)_N\Big(k-j+\frac{p+1}{2}\Big)_N\ge C_{p,N}(1+k)^N.$$
By orthogonality of the Fischer components on $\mathbb S^p$ and \eqref{eq:ordinary-fischer-primitive}, we obtain
$$\|a_{k+2N}\|_{L^2(\mathbb S^p)}\le C_{p,q}(1+k)^{-N}\|b_k\|_{L^2(\mathbb S^p)}.$$
 Since $b_k=g_k|_{r=0}$ and $n=p+2N+1$, the  estimate in \eqref{eq:CK-extension-growth} gives
\begin{equation}\label{eq:ordinary-polynomial-primitive-growth}
\begin{aligned}
\|f_{k+2N}\|_{L^\infty(\mathbb S^n)}
&\le C_{p,q}(1+k)^{n/2+1}\|a_{k+2N}\|_{L^2(\mathbb S^p)}\\
&\le C_{p,q}(1+k)^{(p+3)/2}\|g_k\|_{L^\infty(\mathbb S^n)}.
\end{aligned}
\end{equation}

Fix $0<\rho<R$. Set $m=k+2N$ and put $f_m=0$ for $m<2N$. By \eqref{eq:ordinary-polynomial-primitive-growth} and \eqref{eq:harmonic-homogeneous-bound}, we have
$$\|f_m\|_{L^\infty(\mathbb S^n)}\le C_{p,q}\rho^{2N}(1+m)^{(p+n+3)/2}\rho^{-m}\|g\|_{L^\infty(\partial B_\rho)}.$$
Applying Proposition~\ref{prop:homogeneous-series} to $H_m=f_m$, we obtain, for every $0<r<\rho$ and $h\in\N$,
\begin{equation}\label{eq:ordinary-derivative-series-bound}
\sum_{k\ge0}\|f_{k+2N}\|_{C^h(\overline B_r)}\le C_{p,q,r,\rho,h}\|g\|_{L^\infty(\partial B_\rho)}.
\end{equation}
Thus $Sg:=\sum_{k\ge0}f_{k+2N}$ converges in $C^\infty_{\mathrm{loc}}(B_R)$ and belongs to $\mathcal{SM}_{(p,q)}(B_R)$ by Lemma~\ref{Weierstrass}. By \eqref{eq-polynomial-inverse} and termwise differentiation, we have
$$(-\Delta)^NSg=\sum_{k\ge0}g_k=g.$$
The construction is right $\R_n$-linear, and \eqref{eq:ordinary-derivative-series-bound} gives
$$\|Sg\|_{C^h(\overline B_r)}\le C_{p,q,r,\rho,h}\|g\|_{L^\infty(\partial B_\rho)},\qquad 0<r<\rho<R,\quad h\in\N,$$
which proves the continuity of $S$ in the compact-open $C^\infty$ topology.
\end{proof}

\begin{remark}\label{rem:ordinary-vs-kelvin}
For odd $q=2N+1$ with $N\ge1$, the Fueter--Sce map $(-\Delta)^N$ in Theorem~\ref{thm:ordinary-ball-surjective} is surjective, but it is not injective. Corollary~\ref{thm:ordinary-fueter-kernel} gives
\[
\dim_{\R}\ker\bigl((-\Delta)^N|_{\mathcal{SM}_{(p,q)}(B_R)}\bigr)=
\begin{cases}
2^{n+1}N,&p=0,\\
\infty,&p\ge1.
\end{cases}
\]
See e.g. \cite{Colombo-Sabadini-Sommen-11,Colombo-Sabadini-Sommen-13} for a different proof for the slice-monogenic result.

By Proposition~\ref{ball-odd}, Theorem~\ref{thm:same-ball}, and Lemma~\ref{kelvin}, the differential realization
$$\FF=\mathcal I_{n-1}\circ(-\Delta)^N\circ\mathcal I_p$$
yields the following commutative diagram of right $\R_n$-module isomorphisms:
\[
\xymatrix@C=20pt@R=28pt{
\mathcal{SM}_{(p,q)}(B_R)\ar[r]^{\FF}\ar[d]_{\mathcal I_p}&\mathcal M_{(p,q)}(B_R)\ar[d]^{\mathcal I_{n-1}}\\
\mathcal I_p(\mathcal{SM}_{(p,q)}(B_R))\ar[r]^{(-\Delta)^N}&\mathcal I_{n-1}(\mathcal M_{(p,q)}(B_R)).
}
\]
 In particular, $(-\Delta)^N$ is a topological isomorphism between the two Kelvin image spaces.
\end{remark}

\subsection{Topological isomorphisms  for functions on spherical shells}
Using the Laurent expansion in \cite[Theorem~3.34]{Xu-Sabadini} for partial-slice monogenic functions and its specialization to $(p,q)=(n-1,1)$ for monogenic functions, we extend the topological isomorphism between function spaces on balls established in Theorem~\ref{thm:same-ball} to the corresponding function spaces on spherical shells.

For $0\le r<R\le\infty$, write
$$A_{r,R}=\{\bx\in\R^{n+1}:r<|\bx|<R\},\qquad E_r=\{\bx\in\R^{n+1}:|\bx|>r\}.$$
We use the conventions $1/0=\infty$ and $1/\infty=0$.

\begin{lemma}\label{lem:annular-Laurent-decomposition}
Let $0\le r<R\le\infty$.
\begin{enumerate}
\item[\textup{(i)}] If $f\in\mathcal{SM}_{(p,q)}(A_{r,R})$, then
$$f=f_++f_-,\qquad f_+\in\mathcal{SM}_{(p,q)}(B_R),$$
where $f_-$ is defined on $E_r$ and $\mathcal I_pf_-$ extends to a function in $\mathcal{SM}_{(p,q)}(B_{1/r})$.
\item[\textup{(ii)}] If $g\in\mathcal M_{(p,q)}(A_{r,R})$, then
$$g=g_++g_-,\qquad g_+\in\mathcal M_{(p,q)}(B_R),$$
where $g_-$ is defined on $E_r$ and $\mathcal I_{n-1}g_-$ extends to a function in $\mathcal M_{(p,q)}(B_{1/r})$.
\end{enumerate}
Both decompositions are topological direct sums with respect to the compact-open $C^\infty$ topology.
\end{lemma}
\begin{proof}
\textup{(i)} Let $f\in\mathcal{SM}_{(p,q)}(A_{r,R})$ and first assume $R<\infty$. By \cite[Theorem~3.34]{Xu-Sabadini}, taking into account the normalization of the Fueter polynomials in Definition~\ref{definition-Fueter}, we have the Laurent series expansion
$$f(x)=\sum_{k=0}^{\infty}\sum_{|\mu|=k}\mathcal P_\mu(x)\frac{a_\mu}{\mu!}+\sum_{k=0}^{\infty}\sum_{|\mu|=k}\mathcal Q_\mu(x)b_\mu,$$
where $\mathcal Q_\mu$ is defined as in \cite{Xu-Sabadini} and both series converge locally uniformly on $A_{r,R}$. By Theorem~\ref{bases}, we can write
$$u_k:=\sum_{|\mu|=k}\mathcal P_\mu\frac{a_\mu}{\mu!}=\sum_{|\mu|=k}P_\mu^{(p)}\widetilde a_\mu.$$
Moreover, by the definition of $\mathcal Q_\mu$ in \cite{Xu-Sabadini} and \eqref{Cauchy-kernel}, we have
$$\mathcal Q_\mu=\frac{\mu!}{|\mathbb S^{p+1}|}T_\mu^{(p)}=\frac{\mu!}{|\mathbb S^{p+1}|}\mathcal I_pP_\mu^{(p)}.$$
Setting $\widetilde b_\mu=\frac{\mu!}{|\mathbb S^{p+1}|}b_\mu$ and $v_k=\sum_{|\mu|=k}P_\mu^{(p)}\widetilde b_\mu$, we obtain
$$f=\sum_{k=0}^{\infty}(u_k+\mathcal I_pv_k),\qquad u_k,v_k\in\mathscr P_k^{p,q}.$$

For each fixed $x\ne0$, homogeneity gives
$$f(tx)=\sum_{k\ge0}t^ku_k(x)+\sum_{k\ge0}t^{-p-1-k}(\mathcal I_pv_k)(x),\qquad t\in(r/|x|,R/|x|).$$
Since the two series converge separately for every $t\in(r/|x|,R/|x|)$, replacing $t$ by $z\in\mathbb C$ on the right gives a locally uniformly convergent Laurent series on $r/|x|<|z|<R/|x|$. By the identity theorem for holomorphic functions and the uniqueness of Laurent coefficients, applied componentwise, the values of $f(tx)$ on $(r/|x|,R/|x|)$ uniquely determine $u_k(x)$ and $(\mathcal I_pv_k)(x)$ for every $k$.

For $R=\infty$, we apply \cite[Theorem~3.34]{Xu-Sabadini} on $A_{r,\rho}$ for each finite $\rho>r$. If $r<\rho_1<\rho_2<\infty$, the Laurent expansions of $f$ on $A_{r,\rho_1}$ and $A_{r,\rho_2}$ both represent $f$ on $A_{r,\rho_1}$. By uniqueness of the Laurent coefficients along each ray, the terms $u_k$ and $\mathcal I_pv_k$ are therefore independent of $\rho$ for every $k\ge0$. Since every compact subset of $A_{r,\infty}$ is contained in $A_{r,\rho}$ for some finite $\rho>r$, the two series $\sum_{k\ge0}u_k$ and $\sum_{k\ge0}\mathcal I_pv_k$ converge locally uniformly on $A_{r,\infty}$, and their sum equals $f$ there.

We apply Proposition~\ref{prop:homogeneous-series} to prove that $\sum_k u_k$ converges in $C^\infty_{\mathrm{loc}}(B_R)$ and $\sum_k v_k$ converges in $C^\infty_{\mathrm{loc}}(B_{1/r})$.

Fix $0<t<R$ and choose $\max(r,t)<\sigma<R$. Since $\sum_k u_k$ converges uniformly on $\partial B_\sigma\subset A_{r,R}$, we have $M_\sigma:=\sup_k\|u_k\|_{L^\infty(\partial B_\sigma)}<\infty$. By homogeneity, it follows that
$$\|u_k\|_{L^\infty(\mathbb S^n)}=\sigma^{-k}\|u_k\|_{L^\infty(\partial B_\sigma)}\le M_\sigma\sigma^{-k}.$$
Proposition~\ref{prop:homogeneous-series} with $d=n+1$, $\rho=\sigma$, $M=M_\sigma$ and $\beta=0$ gives convergence of $\sum_k u_k$ in $C^h(\overline B_t)$ for every $h\in\N$. Since $0<t<R$ is arbitrary, the series converges in $C^\infty_{\mathrm{loc}}(B_R)$.

Applying $\mathcal I_p$ to the partial sums of $\sum_k\mathcal I_pv_k$ gives the partial sums of $\sum_k v_k$, since $\mathcal I_p^2=\mathrm{Id}$. Inversion maps compact subsets of $A_{1/R,1/r}$ to compact subsets of $A_{r,R}$, and $K_p$ is bounded on each compact subset of $A_{1/R,1/r}$. Hence $\sum_k v_k$ converges locally uniformly on $A_{1/R,1/r}$. For $0<t<1/r$, choose $\max(1/R,t)<\sigma<1/r$. By homogeneity, we have
$$\|v_k\|_{L^\infty(\mathbb S^n)}\le M'_\sigma\sigma^{-k},\qquad M'_\sigma:=\sup_k\|v_k\|_{L^\infty(\partial B_\sigma)}<\infty.$$
Proposition~\ref{prop:homogeneous-series} with $d=n+1$, $\rho=\sigma$, $M=M'_\sigma$ and $\beta=0$ gives convergence of $\sum_k v_k$ in $C^h(\overline B_t)$ for every $0<t<1/r$ and $h\in\N$, hence in $C^\infty_{\mathrm{loc}}(B_{1/r})$.

Put
$$f_+:=\sum_{k\ge0}u_k,\qquad h_-:=\sum_{k\ge0}v_k,\qquad f_-:=\mathcal I_ph_-\quad\hbox{on }E_r.$$
By Lemma~\ref{Weierstrass}, we have $f_+\in\mathcal{SM}_{(p,q)}(B_R)$ and $h_-\in\mathcal{SM}_{(p,q)}(B_{1/r})$. Moreover, $\sum_k\mathcal I_pv_k$ converges to $f_-$ in $C^\infty_{\mathrm{loc}}(E_r)$, since inversion and multiplication by $K_p$ are smooth away from the origin. Thus $f=f_++f_-$ on $A_{r,R}$.

\textup{(ii)} Let $g\in\mathcal M_{(p,q)}(A_{r,R})$. Since $g$ is monogenic, applying (i) with $(p,q)=(n-1,1)$ gives
$$g=\sum_{k\ge0}(U_k+\mathcal I_{n-1}V_k),$$
where $U_k,V_k$ are homogeneous monogenic polynomials of degree $k$, and $\sum_k U_k$ and $\sum_k V_k$ converge in $C^\infty_{\mathrm{loc}}(B_R)$ and $C^\infty_{\mathrm{loc}}(B_{1/r})$, respectively.

As in the proof of Theorem~\ref{thm:homogeneous-taylor}(ii), we compare coefficients in the representation formula \eqref{Representation-partial-slice} for $g$. By uniqueness of the Laurent coefficients along each ray, $U_k$ and $\mathcal I_{n-1}V_k$ each satisfy \eqref{Representation-partial-slice} on $A_{r,R}$ and hence, by homogeneity, for every $x\ne0$. Lemma~\ref{kelvin} and continuity at the origin then give $U_k,V_k\in\mathscr A_k^{p,q}$.

Denote
$$g_+:=\sum_{k\ge0}U_k\quad\hbox{on }B_R,\qquad g_-:=\mathcal I_{n-1}\big(\sum_{k\ge0}V_k\big)\quad\hbox{on }E_r.$$
As in the proof of Proposition~\ref{ball-odd},  we obtain  $g_+\in\mathcal M_{(p,q)}(B_R)$ and $\mathcal I_{n-1}g_-\in\mathcal M_{(p,q)}(B_{1/r})$. Thus $g=g_++g_-$ on $A_{r,R}$.

For any decomposition $f=f_++f_-$ in (i), expand $f_+$ and $\mathcal I_p f_-$ into homogeneous Taylor series by Theorem~\ref{thm:homogeneous-taylor}. The nonnegative powers in the resulting Laurent expansion come from $f_+$ and the negative powers from $f_-$. Hence the uniqueness of the Laurent coefficients proved in (i) determines $f_+$ and $f_-$ separately. The same argument gives uniqueness in (ii).

It remains to establish the topological direct sum property. For $0<\rho\le\infty$, set
$$X_\rho=\mathcal{SM}_{(p,q)}(B_\rho),\qquad Y_\rho=\mathcal M_{(p,q)}(B_\rho),$$
and let $X(A_{r,R})$ and $Y(A_{r,R})$ denote the corresponding function spaces on $A_{r,R}$. These spaces are closed real linear subspaces of the respective $C^\infty$ spaces, since the defining differential equations and the representation formula \eqref{Representation-partial-slice} are preserved under $C^\infty_{\mathrm{loc}}$ limits. Hence they are Fr\'{e}chet spaces. By existence and uniqueness of the decompositions in (i) and (ii), the maps
\begin{equation}\label{eq:shell-decomposition-maps}
\begin{aligned}
J_p:X_R\times X_{1/r}&\longrightarrow X(A_{r,R}),& J_p(u,v)&=u+\mathcal I_pv,\\
J_{n-1}:Y_R\times Y_{1/r}&\longrightarrow Y(A_{r,R}),& J_{n-1}(u,v)&=u+\mathcal I_{n-1}v
\end{aligned}
\end{equation}
are right $\R_n$-linear bijections. They are continuous by the chain rule, since inversion maps compact subsets of $A_{r,R}$ to compact subsets of $A_{1/R,1/r}$ and $K_p$ and $K_{n-1}$ are smooth away from the origin. By the open mapping theorem for Fr\'{e}chet spaces, both $J_p$ and $J_{n-1}$ are topological isomorphisms.

To identify the topologies on $\mathcal I_p(X_{1/r})$ and $\mathcal I_{n-1}(Y_{1/r})$ with their compact-open $C^\infty$ topologies on $E_r$, consider the Kelvin transforms
$$\mathcal I_p:X_{1/r}\longrightarrow\mathcal I_p(X_{1/r}),\qquad \mathcal I_{n-1}:Y_{1/r}\longrightarrow\mathcal I_{n-1}(Y_{1/r}).$$
For each compact $K\subset E_r$, its image $K'=\{x^{-1}:x\in K\}$ is a compact subset of $B_{1/r}\setminus\{0\}$. Since $(\mathcal I_\lambda h)(x)=K_\lambda(x)h(x^{-1})$, the product and chain rules give
$$\|\mathcal I_\lambda h\|_{C^m(K)}\le C_{\lambda,K,m}\|h\|_{C^m(K')},\qquad m\in\N,$$
which proves continuity of both Kelvin transforms. For their inverses, write $v=\mathcal I_\lambda h$ and fix $0<t<\sigma<1/r$ and $m\in\N$.

 For $\lambda=p$ and $h\in X_{1/r}$, estimate \eqref{eq:input-homogeneous-bound} gives the hypotheses of Proposition~\ref{prop:homogeneous-series} for the homogeneous Taylor terms of $h$ with $\beta=(p+1)/2$. For $\lambda=n-1$ and $h\in Y_{1/r}$, estimate \eqref{eq:harmonic-homogeneous-bound} gives the same hypotheses with $\beta=n/2$. In both cases, $d=n+1$, $\rho=\sigma$ and $M=C_{p,q}\|h\|_{L^\infty(\partial B_\sigma)}$. Proposition~\ref{prop:homogeneous-series} and the triangle inequality give
\begin{equation}\label{eq:Kelvin-exterior-inverse-continuity}
\|h\|_{C^m(\overline B_t)}\le C_{p,q,t,\sigma,m}\|h\|_{L^\infty(\partial B_\sigma)}=C_{p,q,t,\sigma,m}\sigma^{-\lambda-1}\|v\|_{L^\infty(\partial B_{1/\sigma})},
\end{equation}
where the equality follows from $h=\mathcal I_\lambda v$ on $\partial B_\sigma$ and Proposition~\ref{paravectors}. Since $\partial B_{1/\sigma}$ is a compact subset of $E_r$, \eqref{eq:Kelvin-exterior-inverse-continuity} gives continuity of both inverse maps. The proof is complete.
\end{proof}

We now can define and study the twisted Fueter mapping  for functions on spherical shells.

\begin{theorem}[Topological isomorphisms on spherical shells]\label{thm:Kelvin-annuli}
Let $0\le r<R\le\infty$. For $f=f_++f_-$ as in Lemma~\ref{lem:annular-Laurent-decomposition}, define
$$\mathfrak F_{p,q}^{A_{r,R}}f=\FF f_++\mathcal I_{n-1}\FF\mathcal I_pf_-.$$
Then
$$\mathfrak F_{p,q}^{A_{r,R}}:\mathcal{SM}_{(p,q)}(A_{r,R})\xrightarrow{\ \cong\ }\mathcal M_{(p,q)}(A_{r,R})$$
is a topological isomorphism of right $\R_n$-modules with respect to the compact-open $C^\infty$ topology. For $g=g_++g_-$ as in Lemma~\ref{lem:annular-Laurent-decomposition}, its inverse is given by
$$\bigl(\mathfrak F_{p,q}^{A_{r,R}}\bigr)^{-1}g=\FF^{-1}g_++\mathcal I_p\FF^{-1}\mathcal I_{n-1}g_-.$$
\end{theorem}
\begin{proof}
Let $J_p$ and $J_{n-1}$ be the topological isomorphisms defined in \eqref{eq:shell-decomposition-maps}.
By Theorem~\ref{thm:same-ball}, the product map
$$\FF\times\FF:X_R\times X_{1/r}\longrightarrow Y_R\times Y_{1/r},\qquad (u,v)\longmapsto(\FF u,\FF v),$$
is a topological isomorphism of right $\R_n$-modules. Since $J_p^{-1}f=(f_+,\mathcal I_pf_-)$ and $J_{n-1}^{-1}g=(g_+,\mathcal I_{n-1}g_-)$, we have
$$\mathfrak F_{p,q}^{A_{r,R}}=J_{n-1}\circ(\FF\times\FF)\circ J_p^{-1},\qquad \bigl(\mathfrak F_{p,q}^{A_{r,R}}\bigr)^{-1}=J_p\circ(\FF^{-1}\times\FF^{-1})\circ J_{n-1}^{-1}.$$
The assertions follow from the fact that the composition of topological isomorphisms of right $\R_n$-modules is again such an isomorphism. The proof is complete.
\end{proof}

Applying Theorem~\ref{thm:Kelvin-annuli} with $R=\infty$, we obtain the following corollary.
\begin{corollary}\label{cor:Kelvin-exterior}
Let $r\ge0$. The mapping $\mathfrak F_{p,q}^{E_r}:=\mathfrak F_{p,q}^{A_{r,\infty}}$ is a topological isomorphism of right $\R_n$-modules
$$\mathfrak F_{p,q}^{E_r}:\mathcal{SM}_{(p,q)}(E_r)\xrightarrow{\ \cong\ }\mathcal M_{(p,q)}(E_r).$$
\end{corollary}

For any $q\geq1$, the construction of the twisted Fueter mapping on spherical shells in Theorem~\ref{thm:Kelvin-annuli} relies on the Laurent decomposition and does not require the use of the fractional Laplacian.

\begin{remark}
For odd $q=2N+1$ and $f=f_++f_-$ as in Lemma~\ref{lem:annular-Laurent-decomposition}, the twisted Fueter mapping on spherical shells admits the differential representation
$$\mathfrak F_{p,q}^{A_{r,R}}f=\mathcal I_{n-1}(-\Delta)^N\mathcal I_pf_++(-\Delta)^Nf_-\qquad\text{on }A_{r,R}.$$
Indeed, by Proposition~\ref{ball-odd}, we have
$$\FF f_+=\mathcal I_{n-1}(-\Delta)^N\mathcal I_pf_+\qquad\text{on }B_R\setminus\{0\}.$$
On the other hand, putting $h=\mathcal I_pf_-\in\mathcal{SM}_{(p,q)}(B_{1/r})$ and applying Proposition~\ref{ball-odd} to $h$, we obtain
$$\mathcal I_{n-1}\FF\mathcal I_pf_-=\mathcal I_{n-1}\bigl(\mathcal I_{n-1}(-\Delta)^N\mathcal I_ph\bigr)=(-\Delta)^Nf_-\qquad\text{on }E_r.$$
\end{remark}

\appendix
\refstepcounter{section}
\section*{Appendix}
\addcontentsline{toc}{section}{Appendix}

This appendix collects the Jacobi polynomial identities used in Lemma~\ref{lem:CK-poly} and provides the proof of Lemma~\ref{lem:parameter-fischer}.

\subsection{Jacobi polynomials}\label{app:jacobi}
For $\alpha,\beta>-1$ and $j\in\N$, the Jacobi polynomial $P_j^{(\alpha,\beta)}$ is defined by
$$P_j^{(\alpha,\beta)}(t)=\frac{(\alpha+1)_j}{j!}\sum_{\ell=0}^{j}\binom{j}{\ell}\frac{(j+\alpha+\beta+1)_\ell}{(\alpha+1)_\ell}\big(\frac{t-1}{2}\big)^\ell,\qquad t\in[-1,1].$$

The following standard identities are collected from \cite[Eqs.~(4.1.1), (4.3.2), and (4.3.3)]{Szego}.
\begin{proposition}
Let $\alpha,\beta>-1$ and $j\in\N$. Then
\begin{equation}\label{eq:jacobi-endpoint}
P_j^{(\alpha,\beta)}(1)=\frac{\Gamma(j+\alpha+1)}{j!\,\Gamma(\alpha+1)}.
\end{equation}
Moreover, for $0\le s\le1$,
\begin{equation}\label{eq:jacobi-binomial}
P_j^{(\alpha,\beta)}(1-2s)=\sum_{\ell=0}^j\binom{j+\alpha}{j-\ell}\binom{j+\beta}{\ell}(-s)^\ell(1-s)^{j-\ell}.
\end{equation}
For $i,j\in\N$,
\begin{equation}\label{eq:jacobi-orthogonality}
\int_{-1}^1(1-t)^\alpha(1+t)^\beta P_i^{(\alpha,\beta)}(t)P_j^{(\alpha,\beta)}(t)\,dt=\delta_{ij}h_j^{(\alpha,\beta)},
\end{equation}
where
$$\begin{aligned}
h_0^{(\alpha,\beta)}&=\frac{2^{\alpha+\beta+1}\Gamma(\alpha+1)\Gamma(\beta+1)}{\Gamma(\alpha+\beta+2)},\\
h_j^{(\alpha,\beta)}&=\frac{2^{\alpha+\beta+1}\Gamma(j+\alpha+1)\Gamma(j+\beta+1)}{(2j+\alpha+\beta+1)j!\,\Gamma(j+\alpha+\beta+1)}\qquad(j\ge1).
\end{aligned}$$
\end{proposition}

\subsection{Proof of Lemma~\ref{lem:parameter-fischer}}\label{app:parameter-fischer}
We use the notation and assumptions of Lemma~\ref{lem:parameter-fischer}. Unless otherwise stated, the functions and polynomials below depend on $\boldsymbol{x}_p,\boldsymbol t\in\R^{p+1}$.
\begin{proof}
\medskip
\noindent\textbf{\textup{Step 1.}} \textup{Derive the parameter dependence of the scalar Fischer components.}\par

Let
$$\Phi=\Phi(\boldsymbol{x}_p,\boldsymbol t)=1-2\langle\boldsymbol{x}_p,\boldsymbol t\rangle+|\boldsymbol{x}_p|^2|\boldsymbol t|^2.$$
For $\beta>0$ and $m\in\N$, let $S_{\beta,m}(\boldsymbol{x}_p,\boldsymbol t)$ denote the homogeneous part of degree $m$ in $\boldsymbol t$ of the Taylor expansion of $\Phi^{-\beta}$ at $\boldsymbol t=0$. Thus, for each fixed $\boldsymbol{x}_p$ and $\boldsymbol t$ sufficiently close to $0$,
$$\Phi^{-\beta}=\sum_{m=0}^\infty S_{\beta,m}.$$
For each fixed $\boldsymbol t$, write the harmonic Fischer decomposition of $S_{\beta,m}$ with respect to $\boldsymbol{x}_p$ as
\begin{equation}\label{eq:scalar-fischer}
S_{\beta,m}=\sum_{j=0}^{\lfloor m/2\rfloor}|\boldsymbol{x}_p|^{2j}h_{\beta,m,j},\qquad \Delta_ph_{\beta,m,j}=0.\end{equation}
Here $h_{\beta,m,j}(\boldsymbol{x}_p,\boldsymbol t)$ is homogeneous of degree $m-2j$ in $\boldsymbol{x}_p$ and degree $m$ in $\boldsymbol t$.

We first prove that there are polynomials $V_{m,j}(\boldsymbol{x}_p,\boldsymbol t)$, independent of $\beta$, such that
\begin{equation}\label{eq:scalar-fischer-multiplier}
h_{\beta,m,j}=(\beta)_{m-j}\Big(\beta+1-\frac{p+1}{2}\Big)_jV_{m,j}.\end{equation}

Expanding $\Phi^{-\beta}$ gives
\begin{equation}\label{eq:scalar-generating-expansion}
S_{\beta,m}=\sum_{a=0}^{\lfloor m/2\rfloor}\frac{(-1)^a2^{m-2a}(\beta)_{m-a}}{a!(m-2a)!}|\boldsymbol{x}_p|^{2a}|\boldsymbol t|^{2a}\langle\boldsymbol{x}_p,\boldsymbol t\rangle^{m-2a}.\end{equation}
Let $T_m(\boldsymbol{x}_p,\boldsymbol t)$ be the harmonic component of degree $m$ in the Fischer decomposition of $\langle\boldsymbol{x}_p,\boldsymbol t\rangle^m$ with respect to $\boldsymbol{x}_p$. In particular, $T_m$ is independent of $\beta$ and is homogeneous of degree $m$ in both variables.

Since every term with $a\ge1$ in \eqref{eq:scalar-generating-expansion} contains $|\boldsymbol{x}_p|^2$, uniqueness of the Fischer decomposition gives
\begin{equation}\label{eq:fischer-h0}
h_{\beta,m,0}=\frac{2^m(\beta)_m}{m!}T_m.\end{equation}
Thus \eqref{eq:scalar-fischer-multiplier} holds for $j=0$ with
$$V_{m,0}=\frac{2^m}{m!}T_m.$$

Next, direct differentiation gives
$$|\nabla_{\boldsymbol{x}_p}\Phi|^2=4|\boldsymbol t|^2\Phi,\qquad \Delta_p\Phi=2(p+1)|\boldsymbol t|^2.$$
Consequently,
$$\Delta_p\Phi^{-\beta}=4\beta\Big(\beta+1-\frac{p+1}{2}\Big)|\boldsymbol t|^2\Phi^{-(\beta+1)}.$$
Comparing the homogeneous terms of degree $m$ in $\boldsymbol t$, we obtain, for $m\ge2$,
\begin{equation}\label{eq:scalar-laplacian-degree}
\Delta_pS_{\beta,m}=4\beta\Big(\beta+1-\frac{p+1}{2}\Big)|\boldsymbol t|^2S_{\beta+1,m-2}.\end{equation}

For a harmonic polynomial $H(\boldsymbol{x}_p)$ homogeneous of degree $m-2j$, the standard identity
$$\Delta_p\big(|\boldsymbol{x}_p|^{2j}H\big)=4j\Big(m-j+\frac{p-1}{2}\Big)|\boldsymbol{x}_p|^{2j-2}H$$
holds. Applying this identity to \eqref{eq:scalar-fischer} and comparing the harmonic Fischer components in \eqref{eq:scalar-laplacian-degree} yields
\begin{equation}\label{eq:scalar-fischer-recurrence}
j\Big(m-j+\frac{p-1}{2}\Big)h_{\beta,m,j}=\beta\Big(\beta+1-\frac{p+1}{2}\Big)|\boldsymbol t|^2h_{\beta+1,m-2,j-1},\end{equation}
for $1\le j\le\lfloor m/2\rfloor$.

We now prove \eqref{eq:scalar-fischer-multiplier} by induction on $j$. The case $j=0$ follows from \eqref{eq:fischer-h0}. Suppose the assertion holds for $j-1$ for every $m\ge 2(j-1)$ and $\beta>0$. Then
$$h_{\beta+1,m-2,j-1}=(\beta+1)_{m-j-1}\Big(\beta+2-\frac{p+1}{2}\Big)_{j-1}V_{m-2,j-1}.$$
Substituting this into \eqref{eq:scalar-fischer-recurrence} and using
$$\beta(\beta+1)_{m-j-1}=(\beta)_{m-j},$$
$$\Big(\beta+1-\frac{p+1}{2}\Big)\Big(\beta+2-\frac{p+1}{2}\Big)_{j-1}=\Big(\beta+1-\frac{p+1}{2}\Big)_j,$$
we obtain
$$h_{\beta,m,j}=(\beta)_{m-j}\Big(\beta+1-\frac{p+1}{2}\Big)_jV_{m,j},$$
where
\begin{equation}\label{eq:V-fischer-recurrence}
V_{m,j}=\frac{|\boldsymbol t|^2}{j\big(m-j+(p-1)/2\big)}V_{m-2,j-1}.\end{equation}
The denominator is nonzero for $1\le j\le\lfloor m/2\rfloor$. Since $V_{m,0}$ is independent of $\beta$, the recurrence \eqref{eq:V-fischer-recurrence} shows that every $V_{m,j}$ is independent of $\beta$. This proves \eqref{eq:scalar-fischer-multiplier}.

\medskip
\noindent\textbf{\textup{Step 2.}} \textup{Determine the Fischer components of $Q_{\alpha,k}$ for $\alpha>1$.}\par

Let $\alpha>1$ and put $\beta=\alpha-1$. Write
$\overline D_{\boldsymbol t}=\sum_{\ell=0}^p\overline e_\ell\partial_{t_\ell}$
for the conjugate Dirac operator with respect to $\boldsymbol t$.
Since
$$\overline D_{\boldsymbol t}\Phi=2\big(|\boldsymbol{x}_p|^2\overline{\boldsymbol t}-\overline{\boldsymbol{x}}_p\big),$$
the chain rule gives
$$\overline D_{\boldsymbol t}\Phi^{-\beta}=2\beta(\overline{\boldsymbol{x}}_p-|\boldsymbol{x}_p|^2\overline{\boldsymbol t})\Phi^{-(\beta+1)}=2\beta Q_\alpha.$$
Comparing the homogeneous terms of degree $k$ in $\boldsymbol t$, we obtain
$$Q_{\alpha,k}=\frac{1}{2\beta}\overline D_{\boldsymbol t}S_{\beta,k+1}.$$
By \eqref{eq:scalar-fischer}, it holds that
$$S_{\beta,k+1}=\sum_{j=0}^{\lfloor(k+1)/2\rfloor}|\boldsymbol{x}_p|^{2j}h_{\beta,k+1,j}.$$
Since $\overline D_{\boldsymbol t}$ acts only on $\boldsymbol t$, it commutes with $\Delta_p$ and leaves $|\boldsymbol{x}_p|^{2j}$ unchanged. Hence, by uniqueness of the harmonic Fischer decomposition,
\begin{equation}\label{eq:Q-fischer-gradient}
H_{\alpha,k,j}=\frac{1}{2\beta}\overline D_{\boldsymbol t}h_{\beta,k+1,j}.\end{equation}
Substituting \eqref{eq:scalar-fischer-multiplier} with $m=k+1$ into \eqref{eq:Q-fischer-gradient} gives
$$H_{\alpha,k,j}=\frac{(\beta)_{k+1-j}}{2\beta}\Big(\beta+1-\frac{p+1}{2}\Big)_j\overline D_{\boldsymbol t}V_{k+1,j}.$$
For $j\le\lfloor(k+1)/2\rfloor$, we have $k+1-j\ge1$ and
$$\frac{(\beta)_{k+1-j}}{\beta}=(\beta+1)_{k-j}=(\alpha)_{k-j}.$$
Thus
$$H_{\alpha,k,j}=(\alpha)_{k-j}\Big(\alpha-\frac{p+1}{2}\Big)_jU_{k,j},$$
where
$$U_{k,j}(\boldsymbol{x}_p,\boldsymbol t)=\frac12\overline D_{\boldsymbol t}V_{k+1,j}(\boldsymbol{x}_p,\boldsymbol t).$$
By construction, $U_{k,j}$ is a polynomial independent of $\alpha$.

\medskip
\noindent\textbf{\textup{Step 3.}} \textup{Extend \eqref{eq:direct-fischer-multiplier} to all $\alpha\in\R$.}\par

For fixed $k$ and $j$, the coefficients of $Q_{\alpha,k}$ and hence those of its harmonic Fischer components are polynomials in $\alpha$. The right-hand side of \eqref{eq:direct-fischer-multiplier} is also polynomial in $\alpha$. Since the identity \eqref{eq:direct-fischer-multiplier} holds for every $\alpha>1$, it holds for all $\alpha\in\R$. The proof is complete.
\end{proof}

\par
\noindent
\textbf{Author contributions}
All authors have contributed equally to all aspects of this manuscript.
\\
\textbf{Conflict of interest}
There are no financial or non-financial interests that are directly or indirectly related to the work.
\\
\textbf{Data availability}
Data sharing is not applicable to this article, as no datasets were generated during the study.
\\
\textbf{Declaration of AI}
The authors used ChatGPT (GPT-6.2 Sol) to assist with checking their proofs and revising the manuscript. In particular, ChatGPT provided a proof of the right $\R_n$-linear independence of Kelvin polynomials  in Theorem \ref{bases}.  The mathematical research and main results were developed by the authors. All AI-assisted suggestions and revisions were independently verified by the authors.  The authors take full responsibility for the content  of the manuscript.
\vskip 10mm
\end{document}